\documentclass[11pt, a4paper]{article}
\usepackage{amsmath}
\usepackage{amsthm}
\usepackage[numbers]{natbib}
\usepackage{lmodern}
\usepackage{mathpazo}
\usepackage{amssymb}
\usepackage[T1]{fontenc}
\numberwithin{equation}{section}
\usepackage[margin=1in]{geometry}
\usepackage{indentfirst}
\usepackage{enumitem}
\setlist[enumerate,1]{
    label=\textnormal{(\roman*)},
    topsep=4pt,partopsep=0pt,itemsep=3pt,parsep=0pt
}

\usepackage{hyperref}
\hypersetup{
    colorlinks=true,
    allcolors=blue,
    pdftitle={Dimension bounds for modular fusion categories}
}

\newcommand{\OO}{\mathcal O}
\newcommand{\QQ}{\mathbb Q}
\newcommand{\ZZ}{\mathbb Z}
\newcommand{\CC}{\mathbb C}
\newcommand{\FPdim}{\operatorname{FPdim}}
\newcommand{\Gal}{\operatorname{Gal}}
\newcommand{\ord}{\operatorname{ord}}
\newcommand{\Nm}{\operatorname{N}}
\newcommand{\one}{\mathbf 1}
\newcommand{\calC}{\mathcal C}
\newtheorem{thm}{Theorem}[section]
\newtheorem{definition}[thm]{Definition}
\newtheorem{lemma}[thm]{Lemma}
\newtheorem{cor}[thm]{Corollary}
\newtheorem{prop}[thm]{Proposition}
\allowdisplaybreaks[1]
\title{Dimension bounds for modular fusion categories}
\author{Bowen Li}
\date{}

\begin{document}

\maketitle
\begingroup
\renewcommand{\thefootnote}{}
\footnotetext[0]{%
  \begin{minipage}[t]{\dimexpr\linewidth-1.8em\relax}
    \textit{Affiliation:} School of Mathematical Sciences, Shanghai Jiao Tong University.\par
    \textit{Email:} \href{mailto:lbwwysusu@gmail.com}{lbwwysusu@gmail.com}%
  \end{minipage}%
}
\endgroup

\begin{abstract}
We prove that every complex modular fusion category $\calC$ of
rank $r\ge2$ satisfies $\FPdim(\calC)\le\exp(90\cdot 2^r r^7)$.
We refine this bound using the number of distinct Frobenius--Perron
dimensions of simple objects in the largest weakly integral fusion
subcategory of $\calC$. For every $\varepsilon>0$, we also obtain
the uniform bound $\FPdim(\calC)\le\exp(\exp(\varepsilon r))$
for all sufficiently large $r$.
\end{abstract}

\section{Introduction}

Bruillard, Ng, Rowell and Wang proved that there are, up to
equivalence, only finitely many complex modular fusion categories
of any given rank \cite[Theorem~3.1]{BNRW}. They asked whether
one can bound the Frobenius--Perron dimension explicitly in
terms of the rank alone \cite[Question~4.6]{BNRW}.
We give such a bound and a sharper asymptotic estimate.

\begin{thm}\label{main}
\begin{enumerate}
\item Every complex modular fusion category $\calC$ of rank $r\ge2$
satisfies
\begin{equation}\label{explicit}
 \FPdim(\calC)\le\exp\!\bigl(90\cdot2^r r^7\bigr).
\end{equation}
\item For every $\varepsilon>0$ there is an integer
$r_0=r_0(\varepsilon)\ge2$ such that every complex modular fusion
category $\calC$ of rank $r\ge r_0$ satisfies
\begin{equation}\label{sublinear}
 \FPdim(\calC)\le\exp\!\bigl(\exp(\varepsilon r)\bigr).
\end{equation}
\end{enumerate}
\end{thm}

A fusion category is \emph{weakly integral} if its
Frobenius--Perron dimension is an integer. We show in
Proposition~\ref{categorical} that every complex modular fusion
category $\calC$ has a largest weakly integral fusion subcategory
$\mathcal E$. Its M\"uger centralizer $\mathcal E'$ consists
of the objects whose double braiding with every object of
$\mathcal E$ is the identity. The following refinement of
\eqref{explicit} also bounds the dimension of $\mathcal E'$.

\begin{thm}\label{refined}
Let $\calC$ be a complex modular fusion category of rank $r\ge2$,
and let $\mathcal E$ be its largest weakly integral fusion
subcategory.
\begin{enumerate}
\item The centralizer satisfies $\FPdim(\mathcal E')\le\exp(90r^8)$.
\item If $k$ is the number of distinct Frobenius--Perron
dimensions of simple objects of $\mathcal E$, then
\[
 \FPdim(\calC)\le\exp\!\bigl(90r^7(2^{k-1}+r)\bigr).
\]
\end{enumerate}
\end{thm}

In the proof of rank-finiteness, Bruillard et al.\
\cite[\S3.2]{BNRW} use the finiteness of the solutions of a
proper $S$-unit equation up to scaling. To bound the dimension,
we need to estimate the size of the solutions arising from
$\calC$. We isolate a sum of unit fractions with exactly $k$
distinct denominators.

The formal codegree of a character of the fusion ring is the
sum of the squared absolute values of the character on the
simple classes \cite[Example~2.4]{Ostrik}.
Proposition~\ref{module-equivalence} identifies the formal
codegrees that are rational multiples of $\FPdim(\calC)$.
Counted with multiplicity, they are
\[
 \frac{\FPdim(\calC)}{\FPdim(Y)^2},
 \qquad Y\in\operatorname{Irr}(\mathcal E).
\]
Their reciprocals sum to $1/\FPdim(\mathcal E')$.
Index these codegrees by $i\in A$ and write them as $\kappa c_i$,
where the $c_i$ are positive integers with greatest common
divisor one. Then
\[
 \sum_{i\in A}\frac1{c_i}=\frac{\kappa}{\FPdim(\mathcal E')}.
\]
The $c_i$ take exactly $k$ distinct values, and
$\FPdim(\calC)=\kappa\max_{i\in A}c_i$. Since $\kappa$ is an
algebraic integer, the denominator of the sum in lowest terms
divides the norm of $\FPdim(\mathcal E')$.
In Section~\ref{sec:height} we bound this norm by estimating
the valuations of differences of character values. This
bounds $\kappa$ and allows us to estimate the distinct
denominators in increasing order.

The bound for $\log c_i$ doubles at each step, which accounts for
the factor $2^{k-1}$ in Theorem~\ref{refined}\textnormal{(ii)}. To obtain
\eqref{sublinear}, we estimate how many powers of two lie
between $r^{100}$ and the largest $\log c_i$.
In Section~\ref{sec:conclusion} we use Frobenius--Schur
indicators to bound the contribution of large primes to the
denominators and combine this estimate with Evertse's
inequality for sums of integers
\cite[Theorem~2]{Evertse}.

\section{Preliminaries}\label{sec:prelim}

The reciprocals of the formal codegrees are the coefficients
in the character expansion of the trace on the fusion ring.
In Section~\ref{sec:structure} we shall sum a subset of these
coefficients. To estimate the sum, we shall use the fact that
the ratio of a formal codegree to any of its Galois conjugates
is a unit.

\subsection{Modular data and formal codegrees}

We use the same normalization of the modular matrices in
the character formulas below and in the indicator formula
of Section~\ref{sec:formal}.

\begin{definition}\label{def:modular}
\leavevmode\par
\begin{enumerate}
\item A modular fusion category over $\CC$ is a braided spherical
fusion category with nondegenerate braiding. The rank of a fusion
category is the number of isomorphism classes of simple objects.
\item A fusion category is weakly integral if its Frobenius--Perron
dimension is an integer. It is integral if all its simple objects
have integer Frobenius--Perron dimensions.
\item The adjoint subcategory is the fusion subcategory generated
by $X\otimes X^*$ for all simple objects $X$, where $X^*$ denotes
the dual of $X$.
\end{enumerate}
\end{definition}

Throughout the paper, $\calC$ is a complex modular fusion
category of rank $r\ge2$. Choose representatives $X_i$ of the
simple objects, indexed by $0\le i<r$, with $X_0=\one$.
Write $i^*$ for the label determined by $X_{i^*}\simeq X_i^*$.
For a fusion subcategory $\mathcal D$, let
$\operatorname{Irr}(\mathcal D)$ be the set of these
representatives that belong to $\mathcal D$.
The classes $[X_i]$ form a basis of the Grothendieck ring
$K_0(\calC)$, with multiplication induced by the tensor
product. We denote the multiplicity of $X_a$ in $X_i\otimes X_j$
by $N_{ij}^a$.

\begin{definition}[{\cite[\S4.7]{EGNO}}]
\label{def:categorical-dimension}
For the spherical structure $j_X:X\to X^{**}$, the spherical
trace of $f:X\to X$ is
\[
 \operatorname{tr}_X(f)=\operatorname{ev}_{X^*}\circ
 ((j_X\circ f)\otimes\mathrm{id}_{X^*})\circ\operatorname{coev}_X.
\]
Here $X^*$ is the left dual. The categorical dimension of $X$
is $\dim(X)=\operatorname{tr}_X(\mathrm{id}_X)$.
\end{definition}

Write $d_i=\dim(X_i)$ and $D=\dim(\calC)=\sum_i d_i^2$.
Each $d_i$ is real and nonzero, since $d_i^2$ is the positive
squared norm of $X_i$ \cite[(7.70) and Proposition~7.21.14]{EGNO}.
The Frobenius--Perron dimension $\FPdim(X)$ is the spectral
radius of multiplication by $[X]$ on the fusion ring, and
$\FPdim(\calC)=\sum_i\FPdim(X_i)^2$
\cite[\S\S8.1--8.2]{ENO}.

\begin{definition}[{\cite[\S1.3]{DLN}}]
\label{def:ST}
With the dual in the first variable, the $S$-matrix is given by
\[
 S_{ij}=\operatorname{tr}_{X_i^*\otimes X_j}
 (c_{X_j,X_i^*}\circ c_{X_i^*,X_j}).
\]
The $T$-matrix is diagonal, and $T_{ii}$ is the scalar by
which the twist acts on $X_i$. We call $(S,T)$ the modular
data of $\calC$.
\end{definition}

\begin{lemma}[{\cite[\S2.2]{BNRW}}]\label{modular-data}
\leavevmode\par
\begin{enumerate}
\item The matrix $S$ is symmetric, with $S_{0i}=d_i$.
The projective representation of $\mathrm{SL}_2(\ZZ)$
associated with $\calC$ sends
$\left(\begin{smallmatrix}0&-1\\1&0\end{smallmatrix}\right)$
and $\left(\begin{smallmatrix}1&1\\0&1\end{smallmatrix}\right)$
to the classes of $S$ and $T$ in $\mathrm{PGL}_r(\CC)$,
respectively. It admits a linear lift $\rho_{\calC}$ in which
the two generators act by
\[
 s=S/\sqrt D,\qquad t=t_0T=\operatorname{diag}(t_i),
\]
where $\sqrt D>0$ and $t_0$ is a root of unity. The matrix $s$
is unitary, and $sts=t^{-1}st^{-1}$.

\item The unital ring homomorphisms $\chi_i:K_0(\calC)\to\CC$
defined by $\chi_i([X_j])=s_{ji}/s_{0i}$ are precisely the
characters of $K_0(\calC)$. They satisfy
\[
 \chi_i([X_j^*])=\overline{\chi_i([X_j])},\qquad
 |\chi_i([X_j])|\le\FPdim(X_j).
\]
\end{enumerate}
\end{lemma}

\begin{definition}[{\cite[Example~2.4]{Ostrik}}]\label{def:formal-codegree}
The formal codegree of $\chi_i$ is
\[
 f_i=\sum_j\chi_i([X_j])\chi_i([X_j^*])
     =\sum_j|\chi_i([X_j])|^2.
\]
\end{definition}

Put $x_i=1/f_i$, and let $\tau$ be the linear functional on
the fusion ring that extracts the coefficient of $[\one]$.
By Lemma~\ref{modular-data}\textnormal{(ii)}, there is a
unique label $z$ such that $\chi_z=\FPdim$, whereas
$\chi_0([X_j])=d_j$. For $X\simeq X_i$ we also write
$\chi_X=\chi_i$, $f_X=f_i$ and $x_X=x_i$.

\begin{lemma}[{\cite[\S2.2]{BNRW};
\cite[Lemma~2.3, Example~2.4 and \S3.3]{Ostrik}}]
\label{formal-codegrees}
\leavevmode\par
\begin{enumerate}
\item The formal codegrees are positive algebraic integers.
\item The codegrees and the trace satisfy
\begin{equation}\label{codegrees}
 f_i=\frac{D}{d_i^2},\qquad x_i=s_{0i}^2,\qquad
 \sum_i x_i=1,\qquad \tau=\sum_i x_i\chi_i .
\end{equation}
\item We have $f_z=\max_i f_i=\FPdim(\calC)$.
\end{enumerate}
\end{lemma}

\begin{proof}
\textnormal{(i)} Each $\chi_i([X_j])$ is an eigenvalue of an
integral fusion matrix. The assertion follows from
Definition~\ref{def:formal-codegree} and $\chi_i([\one])=1$.

\textnormal{(ii)} The $i$-th column of $s$ has norm one, so
$f_i=1/s_{0i}^2=D/d_i^2$. The first row is real, and row
orthogonality gives
$\sum_i x_i\chi_i([X_j])=\sum_i s_{0i}s_{ji}=\delta_{0j}$.
Taking $j=0$ gives $\sum_i x_i=1$.

\textnormal{(iii)} By Lemma~\ref{modular-data}\textnormal{(ii)},
$f_i\le\sum_j\FPdim(X_j)^2$, with equality for $i=z$.
\end{proof}

To describe the Galois action on the $x_i$, fix a linear
lift $\rho_{\calC}$ as in Lemma~\ref{modular-data}\textnormal{(i)}.
Let $\ell=\ord(t)$ be the order of its diagonal matrix $t$,
and set $F=\QQ(\zeta_\ell)$, where
$\zeta_m=\exp(2\pi\sqrt{-1}/m)$ for $m\ge1$.

\begin{lemma}
\label{galois-data}
\leavevmode\par
\begin{enumerate}
\item \upshape{\cite[Theorem~II(i)--(ii)]{DLN}} The linear lift $\rho_{\calC}$ factors through
$\mathrm{SL}_2(\ZZ/\ell\ZZ)$ and has matrices over $F$.
\item \upshape{\cite[(4-3) and Theorem~II(iii)]{DLN}} For $\sigma\in\Gal(F/\QQ)$ with $\sigma(\zeta_\ell)=\zeta_\ell^a$,
let $\widehat\sigma$ be the permutation of the labels determined
by $\chi_{\widehat\sigma(i)}=\sigma\circ\chi_i$. Then
\begin{equation}\label{galois}
 \sigma(s_{ij})=\epsilon_\sigma(i)s_{\widehat\sigma(i),j}
 =\epsilon_\sigma(j)s_{i,\widehat\sigma(j)},\qquad
 t_{\widehat\sigma(i)}=t_i^{a^2},\qquad \epsilon_\sigma(i)\in\{\pm1\}.
\end{equation}
In particular, every Galois conjugate of $s$ is unitary.
\item \upshape{\cite[Remark~4.5]{DLN}} For $\sigma$ and $a$ as in \textnormal{(ii)}, the matrix of
$\operatorname{diag}(a,a^{-1})$ under $\rho_{\calC}$ is
$\sigma(s)s^{-1}$, where $a^{-1}$ is taken modulo $\ell$.
\end{enumerate}
\end{lemma}

The numbers $x_i=d_i^2/D$ lie in $K=\QQ(d_0,\ldots,d_{r-1})$.
Since $d_i=s_{0i}/s_{00}$, the field $K$ is a real subfield
of the abelian extension $F/\QQ$. In particular, $K$ is totally
real and abelian over $\QQ$. Set $d=[K:\QQ]$ and $G=\Gal(K/\QQ)$.
We write $\OO_K^\times$ for the unit group of its ring of integers.

For $\sigma\in G$, choose an extension $\widetilde\sigma$ to $F$
and put
$Y_\sigma=X_{\widehat{\widetilde\sigma}(0)}$ and
$y_\sigma=[Y_\sigma\otimes Y_\sigma^*]$.
Ostrik's theorem on formal codegrees \cite[Theorem~1.2]{Ostrik}
implies that $\sigma(x_i)/x_i$ is a unit. We shall use its
explicit expression as a character value on $y_\sigma$.

\begin{lemma}\label{galois-ratios}
\leavevmode\par
\begin{enumerate}
\item The object $Y_\sigma$ is independent of the chosen extension
of $\sigma$ and is self-dual. Moreover, $d\le r$.
\item Each $x_i$ is a totally positive element of $K$.
For $\sigma\in G$ and any extension $\widetilde\sigma$ to $F$,
\begin{equation}\label{ratio}
 \sigma(x_i)=x_{\widehat{\widetilde\sigma}(i)},\qquad
 \frac{\sigma(x_i)}{x_i}=\chi_i(y_\sigma)\in\OO_K^\times .
\end{equation}
\end{enumerate}
\end{lemma}
\begin{proof}
\textnormal{(i)} Since $\chi_0([X_j])=d_j$, we have
$\chi_{Y_\sigma}([X_j])=\sigma(d_j)$ for every $j$.
Thus the label of $Y_\sigma$ is independent of the extension.
Conversely, these values determine $\sigma$ because the $d_j$
generate $K$. Hence $d\le r$.
By symmetry of $s$ and Lemma~\ref{modular-data}\textnormal{(ii)},
$\chi_{Y_\sigma^*}([X_j])=\overline{\chi_{Y_\sigma}([X_j])}$.
As $K$ is totally real, the two characters coincide, so
$Y_\sigma$ is self-dual.

\textnormal{(ii)} By \eqref{codegrees}, $x_i=d_i^2/D\in K$. Applying
\eqref{galois} to $s_{0i}$ and squaring eliminates the signs.
The column permutation gives
$\sigma(x_i)=x_{\widehat{\widetilde\sigma}(i)}$, so all
conjugates of $x_i$ are positive. The row permutation gives
\[
 \frac{\sigma(x_i)}{x_i}
 =\left(\frac{s_{\widehat{\widetilde\sigma}(0),i}}{s_{0i}}\right)^2
 =\chi_i([Y_\sigma])^2=\chi_i(y_\sigma).
\]
Each $\chi_i([X_j])$ is an eigenvalue of an integral
fusion matrix. Hence $\chi_i(y_\sigma)$ is an algebraic integer.
Its norm is $\Nm_{K/\QQ}(\sigma(x_i))/\Nm_{K/\QQ}(x_i)=1$,
so it is a unit.
\end{proof}

\subsection{Norms, valuations and units}\label{sec:arithmetic}

The units in \eqref{ratio} imply that the valuation of a
formal codegree at a prime above $p$ depends only on $p$.
We shall use this both in $K$ and in the field $F$ of the
modular representation, so we choose compatible normalizations.

\begin{definition}\label{def:valuations}
\leavevmode\par
\begin{enumerate}
\item The ring of integers $\OO_K$ consists of the elements of $K$
satisfying monic polynomials over $\ZZ$. Its units are the elements of $\OO_K$
whose inverses also belong to $\OO_K$.
\item For a prime number $p$, we write $\mathfrak p\mid p$ if
the prime ideal $\mathfrak p$ of $\OO_K$ divides $p\OO_K$.
Its exponent in $p\OO_K$ is the ramification index
$e_{\mathfrak p}$, and its residue degree is
$f_{\mathfrak p}=[\OO_K/\mathfrak p:\mathbb F_p]$.
\item For $a\in K^\times$, the normalized valuation is
$v_{\mathfrak p}(a)=\ord_{\mathfrak p}(a)/e_{\mathfrak p}$,
where $\ord_{\mathfrak p}(a)$ is the exponent of $\mathfrak p$
in $a\OO_K$. Put $v_{\mathfrak p}(0)=+\infty$.
\item The field norm is
$\Nm_{K/\QQ}(a)=\prod_{\sigma\in G}\sigma(a)$.
\end{enumerate}
\end{definition}

\begin{lemma}[{\cite[Chapter~I, \S11 and Propositions~6.1, 8.2]{Neukirch}}]
\label{norm-valuations}
\leavevmode\par
\begin{enumerate}
\item The valuations satisfy $v_{\mathfrak p}(p)=1$ and
$v_{\mathfrak p}(ab)=v_{\mathfrak p}(a)+v_{\mathfrak p}(b)$, and
\[
 v_{\mathfrak p}(a+b)\ge
 \min\{v_{\mathfrak p}(a),v_{\mathfrak p}(b)\},
\]
with equality when $v_{\mathfrak p}(a)\ne v_{\mathfrak p}(b)$.
\item An element of $K$ is integral if and only if all its
finite valuations are nonnegative. It is a unit if and only
if they are all zero.
\item For each rational prime $p$,
$\sum_{\mathfrak p\mid p}e_{\mathfrak p}f_{\mathfrak p}=d$,
where $d=[K:\QQ]$ is the degree of $K$. For $a\in K^\times$,
\begin{equation}\label{norm}
 \log|\Nm_{K/\QQ}(a)|
 =\sum_p\sum_{\mathfrak p\mid p}
 e_{\mathfrak p}f_{\mathfrak p}v_{\mathfrak p}(a)\log p.
\end{equation}
\end{enumerate}
\end{lemma}

We use the normalization $v_{\mathfrak p}(p)=1$ for
$\mathfrak p\mid p$ in all finite extensions as well.
For elements integral at $\mathfrak p$, the congruence $a\equiv b\pmod{\mathfrak p}$
means that $v_{\mathfrak p}(a-b)>0$.

If $v_{\mathfrak p}(a)$ is independent of the prime
$\mathfrak p\mid p$, we denote its common value by $v_p(a)$.
In particular, $v_p(f_i)$ is well defined because the primes
above $p$ are conjugate and $\sigma(f_i)/f_i$ is a unit by
\eqref{ratio}.

\begin{definition}\label{def:height}
The logarithmic height of a unit $u\in\OO_K^\times$ is
\[
 h(u)=\frac1d\sum_{\sigma\in G}\log\max(1,|\sigma(u)|).
\]
Here $G=\Gal(K/\QQ)$ indexes the $d$ real embeddings of $K$.
\end{definition}

\begin{lemma}\label{unit-inequalities}
Let $u,v\in\OO_K^\times$.
\begin{enumerate}
\item For $a\in\ZZ$ we have $h(u^a)=|a|h(u)$, in particular
$h(u^{-1})=h(u)$, and $h(uv)\le h(u)+h(v)$.
\item If $u\ne1$, then for every prime $p$,
\begin{equation}\label{valuation-height}
 \frac1d\sum_{\mathfrak p\mid p}
 e_{\mathfrak p}f_{\mathfrak p}v_{\mathfrak p}(u-1)\log p
 \le h(u)+\log2 .
\end{equation}
\end{enumerate}
\end{lemma}
\begin{proof}
\textnormal{(i)} For each $\sigma\in G$, we have
$\log\max(1,|\sigma(u)|^{-1})
=\log\max(1,|\sigma(u)|)-\log|\sigma(u)|$.
Summing over $\sigma$ and using $\log|\Nm_{K/\QQ}(u)|=0$
gives $h(u^{-1})=h(u)$. For $a\ge0$ the power formula follows
term by term, and for $a<0$ it follows by inversion.
The bound for $h(uv)$ follows from
$\max(1,|xy|)\le\max(1,|x|)\max(1,|y|)$.

\textnormal{(ii)} Suppose $u\ne1$. Since $u-1$ is integral, all terms in the
sum in \eqref{norm} are nonnegative. The contribution from
the primes above $p$ is therefore at most
\[
 \log|\Nm_{K/\QQ}(u-1)|
 =\sum_{\sigma\in G}\log|\sigma(u)-1|
 \le d\bigl(h(u)+\log2\bigr),
\]
using $|\sigma(u)-1|\le2\max(1,|\sigma(u)|)$.
\end{proof}

Since $K$ is totally real, its only roots of unity are $\pm1$.
Write $U=\OO_K^\times/\{\pm1\}$ and denote the class of a unit
$u$ by $[u]$. The action of $G$ on $K$ induces an action on $U$.

\begin{lemma}[{\cite[Proposition~I.7.1 and Theorem~I.7.3]{Neukirch}}]
\label{unit-lattice}
The map $u\mapsto(\log|\sigma(u)|)_{\sigma\in G}$ identifies
$U$ with a full lattice in
$\{(v_\sigma)_{\sigma\in G}:\sum_\sigma v_\sigma=0\}$.
\end{lemma}

The action of $G$ permutes the logarithmic coordinates by
translation. Thus the regular representation is the direct
sum of the constant functions and the hyperplane in
Lemma~\ref{unit-lattice}.

\begin{lemma}[{\cite[\S6]{Martinet}}]\label{unit-characters}
The representation $U\otimes_{\mathbb Z}\mathbb C$ is the direct
sum of the nontrivial characters of $G$, each with multiplicity one.
\end{lemma}

For the local estimates in Lemma~\ref{ratio-valuations},
we need a single lift of Frobenius at all primes above $p$,
even when $p$ ramifies.

\begin{lemma}\label{frobenius-lift}
For every rational prime $p$ there exists $\rho\in G$ such that
\[
  \rho(a)\equiv a^p\pmod{\mathfrak p}
\]
for all $a\in\OO_K$ and all $\mathfrak p\mid p$.
\end{lemma}
\begin{proof}
Fix a prime $\mathfrak p\mid p$. By
\cite[Chapter~I, Propositions~9.1 and~9.4]{Neukirch}, the Frobenius
automorphism of $\OO_K/\mathfrak p$ lifts to an element
$\rho$ of the decomposition group of $\mathfrak p$.
At $\sigma(\mathfrak p)$ the conjugate $\sigma\rho\sigma^{-1}$
induces Frobenius. Since $G$ is abelian and acts transitively
on the primes above $p$, the same $\rho$ induces Frobenius
at every such prime.
\end{proof}

To find a unit of small height in a given nonzero
$\QQ[G]$-submodule of $U\otimes_\ZZ\QQ$, we shall use a
character occurring in its complexification. Our height
bound will depend on the conductor of this character.

\begin{definition}\label{def:dirichlet}
A Dirichlet character modulo $n$ is a homomorphism
$(\ZZ/n\ZZ)^\times\to\CC^\times$. Its conductor is the least
positive divisor $m$ of $n$ such that the character factors
through reduction modulo $m$, i.e., its value on a unit depends
only on the residue class modulo $m$. The character is primitive
if $m=n$ and even if its value at $-1$ is $1$.
\end{definition}

\begin{lemma}\label{dirichlet-pullback}
Let $\chi$ be a character of $G$ of order $a$.
\begin{enumerate}
\item Its pullback along the restriction map
$(\ZZ/\ell\ZZ)^\times\simeq\Gal(F/\QQ)\to G$ is an even
Dirichlet character modulo $\ell$.
\item If $m$ is the conductor of this pullback, then
\[
 K^{\ker\chi}\subseteq\QQ(\zeta_m),\qquad
 [K^{\ker\chi}:\QQ]=a.
\]
\end{enumerate}
\end{lemma}
\begin{proof}
\textnormal{(i)} The pullback is even because $-1$ acts on $F$
by complex conjugation and fixes $K$.

\textnormal{(ii)} Since the pullback factors modulo $m$,
every automorphism of $F$ fixing $\QQ(\zeta_m)$ fixes
$K^{\ker\chi}$. The degree of $K^{\ker\chi}$ is
$[G:\ker\chi]=a$.
\end{proof}

For a character $\chi$ of $G$, we call the conductor of its
pullback the conductor of $\chi$. We also denote by $\chi$
the primitive Dirichlet character modulo this conductor that
induces the pullback. The following nonvanishing result will
ensure that the unit constructed in Lemma~\ref{unit-height}
has a nonzero component at the chosen character.

\begin{lemma}[{\cite[Corollary~4.4 and Theorem~4.9]{Washington}}]
\label{cyclotomic-nonvanishing}
Let $\chi$ be a primitive Dirichlet character modulo $m$.
If $\chi$ is nontrivial and $\chi(-1)=1$, then
\begin{equation}\label{cyclotomic-log}
 \sum_{v\in(\ZZ/m\ZZ)^\times}
 \overline{\chi(v)}\log|1-\zeta_m^v|\ne0 .
\end{equation}
\end{lemma}

\section{The largest weakly integral subcategory}\label{sec:structure}

By \eqref{ratio}, we can test whether $x_i/x_z$ is rational
by evaluating $\chi_i$ on the classes $y_\sigma$. The fusion
subcategory generated by the objects $Y_\sigma\otimes Y_\sigma^*$
determines the sum of the $x_i$ for which this holds.
Its centralizer will allow us to identify the individual
summands.

\begin{definition}
For a fusion subcategory $\mathcal D\subseteq\calC$, its
M\"uger centralizer $\mathcal D'$ consists of the objects $V$
such that $c_{X,V}\circ c_{V,X}=\mathrm{id}_{V\otimes X}$
for every $X\in\mathcal D$.
\end{definition}

\begin{lemma}[{\cite[Theorems~3.10(ii) and~3.14]{DGNO}}]
\label{centralizer-dimension}
For every fusion subcategory $\mathcal D\subseteq\calC$,
\[
 \mathcal D''=\mathcal D,\qquad
 \FPdim(\mathcal D)\FPdim(\mathcal D')=\FPdim(\calC).
\]
\end{lemma}

\begin{definition}\label{def:subcategory}
Let $\mathcal B$ be the fusion subcategory generated by the
objects $Y_\sigma\otimes Y_\sigma^*$, where $\sigma\in G$ and
$Y_\sigma$ is as in Lemma~\ref{galois-ratios}.
Set $\mathcal E=\mathcal B'$ and
$A=\{i:x_i/x_z\in\QQ\}$.
\end{definition}

\begin{lemma}\label{codegree-mass}
\leavevmode\par
\begin{enumerate}
\item We have
\begin{equation}\label{mass}
 \sum_{i\in A}x_i=\frac{1}{\FPdim(\mathcal B)}.
\end{equation}
\item The category $\mathcal E$ is weakly integral. More precisely,
$\FPdim(\mathcal E)=\FPdim(\calC)/\FPdim(\mathcal B)\in\ZZ$.
\end{enumerate}
\end{lemma}

\begin{proof}
\textnormal{(i)} For $\sigma\in G$, the choice of $z$ and \eqref{ratio} give
\[
 \frac{\sigma(x_i/x_z)}{x_i/x_z}
 =\frac{\sigma(x_i)/x_i}{\sigma(x_z)/x_z}
 =\frac{\chi_i(y_\sigma)}{\FPdim(y_\sigma)}.
\]
Since $x_i/x_z\in K$ and $K^G=\QQ$, we have $i\in A$ if and
only if $\chi_i$ and $\FPdim$ agree on every $y_\sigma$.

Extend $\tau$ and the characters linearly to the complexified
fusion ring and consider the regular element
\[
 R_{\mathcal B}=\sum_{Y\in\operatorname{Irr}(\mathcal B)}
 \FPdim(Y)[Y].
\]
We apply \cite[Theorem~5.7 and (5.2)]{BP} to $\sum_{\sigma\in G}y_\sigma$
in this ring. It is commutative with
nonnegative structure constants, and the coefficient of $[\one]$
in $[X][X^*]$ is $1$ for each simple $X$. Thus the weights in
the regular element formula \cite[(5.2)]{BP} are all $1$. The simple constituents of the
sum generate $\mathcal B$. Moreover,
\[
 0<\chi_i(y_\sigma)=|\chi_i([Y_\sigma])|^2
 \le\FPdim(y_\sigma)
\]
by \eqref{ratio} and Lemma~\ref{modular-data}\textnormal{(ii)}.
Consequently $\chi_i$ agrees with $\FPdim$ on the sum precisely
when it does so on every summand, that is, when $i\in A$.
By the cited theorem, $R_{\mathcal B}/\FPdim(\mathcal B)$ is
the sum of the primitive idempotents corresponding to these
characters. Evaluating at $\chi_i$ gives
\[
 \chi_i\left(\frac{R_{\mathcal B}}{\FPdim(\mathcal B)}\right)
 =\begin{cases}
    1,&i\in A,\\
    0,&i\notin A.
  \end{cases}
\]
Taking the coefficient of $[\one]$ and using \eqref{codegrees},
we obtain
\[
 \frac{1}{\FPdim(\mathcal B)}
 =\tau\left(\frac{R_{\mathcal B}}{\FPdim(\mathcal B)}\right)
 =\sum_{i\in A}x_i.
\]

\textnormal{(ii)} Since $\mathcal E=\mathcal B'$,
Lemma~\ref{centralizer-dimension} and
\eqref{mass} give
\[
 \FPdim(\mathcal E)=\frac{\FPdim(\calC)}{\FPdim(\mathcal B)}
 =\sum_{i\in A}\frac{x_i}{x_z},
\]
where $x_z^{-1}=\FPdim(\calC)$. The right-hand side is rational
by the definition of $A$. The left-hand side is an algebraic
integer, since it is a sum of squares of eigenvalues of integral
fusion matrices. Hence $\FPdim(\mathcal E)$ is an integer.
\end{proof}

The inclusion of a weakly integral fusion subcategory in
$\mathcal E$ will follow from the integrality of the
categorical dimensions on its adjoint subcategory.

\begin{prop}\label{categorical}
The subcategory $\mathcal E$ is the largest weakly integral
fusion subcategory of $\calC$.
\end{prop}

\begin{proof}
By Lemma~\ref{codegree-mass}\textnormal{(ii)}, $\mathcal E$ is weakly integral.
Let $\mathcal D\subseteq\calC$ be a weakly integral fusion
subcategory. To prove $\mathcal D\subseteq\mathcal E=\mathcal B'$,
it suffices to show that each $Y_\sigma\otimes Y_\sigma^*$
centralizes every simple object of $\mathcal D$.

Since the spherical structure restricts to $\mathcal D$,
the squared norm of a simple $X\in\mathcal D$ is
$\dim(X)^2$ \cite[Corollary~2.10]{ENO}. Weak integrality gives
$\dim(\mathcal D)=\FPdim(\mathcal D)$
\cite[Proposition~8.24]{ENO}, and hence
\[
 \dim(X)^2=\FPdim(X)^2\qquad(X\in\operatorname{Irr}(\mathcal D))
\]
by \cite[Proposition~8.21]{ENO}. Indeed, equality of the sums
forces equality in each inequality $\dim(X)^2\le\FPdim(X)^2$. Since the adjoint subcategory $\mathcal D_{\mathrm{ad}}$
is integral \cite[Proposition~8.27]{ENO}, it follows that
$\dim(X)=\pm\FPdim(X)\in\ZZ$ for $X\in\operatorname{Irr}(\mathcal D_{\mathrm{ad}})$.

Fix $\sigma\in G$ and a simple $X\in\mathcal D_{\mathrm{ad}}$.
Then $X^*\in\mathcal D_{\mathrm{ad}}$ and
$\dim(X^*)=\dim(X)\in\ZZ$. Since we dualize the first
variable in Definition~\ref{def:ST}, we evaluate $\chi_{Y_\sigma}$ at $[X^*]$
and use $X^{**}\simeq X$. Combining
Lemma~\ref{modular-data}\textnormal{(ii)} with the identity
$\chi_{Y_\sigma}([X^*])=\sigma(\dim(X^*))$ from the proof of
Lemma~\ref{galois-ratios}\textnormal{(i)} gives
\[
 \frac{\operatorname{tr}_{X\otimes Y_\sigma}
     (c_{Y_\sigma,X}\circ c_{X,Y_\sigma})}
      {\dim(X)\dim(Y_\sigma)}
 =\frac{\chi_{Y_\sigma}([X^*])}{\dim(X)}
 =\frac{\sigma(\dim(X^*))}{\dim(X)}=1,
\]
since $\sigma$ fixes the integer $\dim(X^*)$.
As this holds for every simple $X\in\mathcal D_{\mathrm{ad}}$,
the centralizer criterion \cite[Proposition~C.3(i)]{DGNO}
gives $Y_\sigma\in(\mathcal D_{\mathrm{ad}})'$.

For a simple object $Y_\sigma$, this is equivalent to
$Y_\sigma\otimes Y_\sigma^*\in\mathcal D'$
by \cite[Definition~3.23 and Proposition~3.25]{DGNO}.
Thus $\mathcal B\subseteq\mathcal D'$.
Taking centralizers reverses the inclusion, so
Lemma~\ref{centralizer-dimension} gives
$\mathcal D=\mathcal D''\subseteq\mathcal B'=\mathcal E$.
\end{proof}

Equation~\eqref{mass} determines the sum of the $x_i$ over $A$.
For Theorem~\ref{refined}\textnormal{(ii)} we also need to count their distinct
values. Tensoring with $X_z$, where $\chi_z=\FPdim$, gives the
required correspondence. We view $\mathcal E$ and $\calC$
as left $\mathcal E$-module categories under tensor product.

\begin{prop}\label{module-equivalence}
The functor $\mathcal E\longrightarrow\calC$ given by
$Y\longmapsto Y\otimes X_z$ is a fully faithful
$\mathcal E$-module functor. It induces a bijection between
the simple classes of $\mathcal E$ and the simple classes of
$\calC$ with labels in $A$. Moreover,
\begin{equation}\label{simple-codegrees}
 f_{Y\otimes X_z}=\frac{\FPdim(\calC)}{\FPdim(Y)^2}
 \qquad(Y\in\operatorname{Irr}(\mathcal E)).
\end{equation}
\end{prop}

\begin{proof}
For $Y\in\operatorname{Irr}(\mathcal E)$, let $N_{Yi}^j$ be the
multiplicity of $X_j$ in $Y\otimes X_i$. By rigidity,
$N_{Yz}^z$ is the multiplicity of $Y$ in $X_z\otimes X_z^*$.
We shall prove that $N_{Yz}^z=\delta_{Y,\one}$ by showing that
the sum of these multiplicities weighted by $\dim(Y)$ is $1$.
The unit already contributes $1$, so we must rule out cancellation.

Weak integrality of $\mathcal E$ gives
$|\dim(Y)|=\FPdim(Y)$ and $\dim(\mathcal E)=\FPdim(\mathcal E)$,
as in the proof of Proposition~\ref{categorical}.
We first show that $\dim(Y)>0$ whenever $N_{Yz}^z>0$.
Set $M_Y=(N_{Yi}^j)_{i,j}$, $\mathbf d=(d_i)_i$ and
$\mathbf p=(\FPdim(X_i))_i$. The multiplicativity of the two
dimension functions gives $M_Y\mathbf d=\dim(Y)\mathbf d$
and $M_{Y^*}\mathbf p=\FPdim(Y^*)\mathbf p$.
By Frobenius reciprocity, $N_{Yi}^j=N_{Y^*j}^i$, so
$M_Y^{\mathsf T}=M_{Y^*}$. Since $\FPdim(Y^*)=\FPdim(Y)$,
$\mathbf p^{\mathsf T}M_Y=\FPdim(Y)\mathbf p^{\mathsf T}$.
Applying the triangle inequality in each row gives
\[
 M_Y|\mathbf d|\ge |M_Y\mathbf d|=\FPdim(Y)|\mathbf d|.
\]
The two sides have the same scalar product with $\mathbf p$
by the preceding left eigenvector identity.
As every entry of $\mathbf p$ is positive, equality holds in
every row. In row $z$ we obtain
\[
 \sum_jN_{Yz}^j|d_j|
 =\left|\sum_jN_{Yz}^j d_j\right|
 =|\dim(Y)d_z|.
\]
All nonzero summands inside the absolute value therefore have the
sign of $\dim(Y)d_z$. If the term with $j=z$ is nonzero, its
sign is the sign of $d_z$. Hence
\begin{equation}\label{sign}
 N_{Yz}^z>0\quad\Longrightarrow\quad\dim(Y)>0 .
\end{equation}

To compute the weighted sum, note that the coefficient of
$[\one]$ in $[X_i][X_z^*]$ is $\delta_{iz}$. Thus $N_{Yz}^z=\tau([Y][X_z][X_z^*])$.
Using \eqref{codegrees} and
Lemma~\ref{modular-data}\textnormal{(ii)}, we obtain
\[
 N_{Yz}^z=\sum_j x_j\chi_j([Y])\,|\chi_j([X_z])|^2
 =\sum_j |s_{zj}|^2\chi_j([Y]).
\]
The last equality uses $\chi_j([X_z])=s_{zj}/s_{0j}$ and
$x_j=|s_{0j}|^2$. To sum over $Y$, observe that
\[
 \frac{\chi_j([Y])}{\dim(Y)}
 =\frac{\operatorname{tr}_{Y^*\otimes X_j}
 (c_{X_j,Y^*}\circ c_{Y^*,X_j})}{\dim(Y^*)\dim(X_j)}
\]
by Definition~\ref{def:ST} and $\dim(Y^*)=\dim(Y)$.
Multiplying this normalized trace by $\dim(Y^*)^2$ gives
$\dim(Y)\chi_j([Y])$. Since duality permutes the simple
classes of $\mathcal E$, \cite[Proposition~C.3(i)--(ii)]{DGNO}
gives
\[
 \sum_{Y\in\operatorname{Irr}(\mathcal E)}\dim(Y)\chi_j([Y])
 =\begin{cases}
    \dim(\mathcal E),& X_j\in\operatorname{Irr}(\mathcal E'),\\
    0,& X_j\notin\operatorname{Irr}(\mathcal E').
   \end{cases}
\]

We multiply the formula for $N_{Yz}^z$ by $\dim(Y)$ and sum
over $Y$. After interchanging the sums, only the terms with
$X_j\in\mathcal E'=\mathcal B$ remain. By symmetry of $s$
and the choice of $z$,
$s_{zj}=s_{jz}=s_{0z}\FPdim(X_j)$ and
$|s_{0z}|^2=x_z=1/\FPdim(\calC)$. Consequently
\[
 \sum_{Y\in\operatorname{Irr}(\mathcal E)}\dim(Y)N_{Yz}^z
 =\FPdim(\mathcal E)
   \sum_{X_j\in\operatorname{Irr}(\mathcal B)}|s_{zj}|^2
 =\frac{\FPdim(\mathcal E)\FPdim(\mathcal B)}{\FPdim(\calC)}
 =1.
\]
Here the last equality is the dimension formula of
Lemma~\ref{centralizer-dimension}. The term for $\one$ on the
left is $1$, and every other nonzero term would be positive
by \eqref{sign}. Thus $N_{Yz}^z=\delta_{Y,\one}$.

To deduce full faithfulness, let $U,V\in\mathcal E$.
Rigidity gives
\[
 \operatorname{Hom}_{\calC}(U\otimes X_z,V\otimes X_z)
 \simeq \operatorname{Hom}_{\calC}(V^*\otimes U,X_z\otimes X_z^*).
\]
For $f:U\to V$, the image of $f\otimes\mathrm{id}_{X_z}$
under this isomorphism is
$\operatorname{coev}_{X_z}\circ\operatorname{ev}_V\circ
(\mathrm{id}_{V^*}\otimes f)$. The unit occurs once in
$X_z\otimes X_z^*$ and is its only simple constituent in
$\mathcal E$. Since $V^*\otimes U$ belongs to $\mathcal E$,
postcomposition with the nonzero $\operatorname{coev}_{X_z}$
identifies $\operatorname{Hom}_{\calC}(V^*\otimes U,\one)$
with $\operatorname{Hom}_{\calC}(V^*\otimes U,X_z\otimes X_z^*)$.
The former is identified with $\operatorname{Hom}_{\mathcal E}(U,V)$
by rigidity and fullness of $\mathcal E\subseteq\calC$.
Thus $f\mapsto f\otimes\mathrm{id}_{X_z}$ is an isomorphism
on Hom spaces. The module constraint for $P,U\in\mathcal E$
is the associator
$(P\otimes U)\otimes X_z\to P\otimes(U\otimes X_z)$.
It is natural, and its coherence diagrams follow from the
pentagon and the unit axioms.

By full faithfulness, the images of distinct simple
representatives have one-dimensional endomorphism spaces and
no nonzero morphisms between them. Semisimplicity therefore
implies that these images are simple and pairwise nonisomorphic.
For each $Y\in\operatorname{Irr}(\mathcal E)$, multiplicativity
of dimension and \eqref{codegrees} give
\[
 \frac{x_{Y\otimes X_z}}{x_z}
 =\frac{\dim(Y\otimes X_z)^2}{\dim(X_z)^2}
 =\dim(Y)^2=\FPdim(Y)^2.
\]
This ratio is an integer by \cite[Proposition~8.27]{ENO}, applied
to the weakly integral category $\mathcal E$, so the label of
$Y\otimes X_z$ lies in $A$. To see that these distinct labels
exhaust $A$, we sum over $Y$ and use \eqref{mass} to obtain
\[
 \sum_{Y\in\operatorname{Irr}(\mathcal E)}x_{Y\otimes X_z}
 =x_z\FPdim(\mathcal E)=\frac{1}{\FPdim(\mathcal B)}
 =\sum_{i\in A}x_i.
\]
Since all $x_i$ are positive, no label is missing.
Finally, $x_{Y\otimes X_z}=x_z\FPdim(Y)^2$ and
$x_z^{-1}=\FPdim(\calC)$ give \eqref{simple-codegrees}.
\end{proof}

\section{Conductors and Frobenius--Schur indicators}\label{sec:formal}

To estimate the sum in \eqref{mass}, we need to know
which primes can divide a formal codegree. We first bound
$\sum_{p\mid\ell}(p+1)$ and $\varphi(m)$, where $m$ is the
conductor of a character of $G$ and $\varphi$ is Euler's
totient function. Both bounds come from the action by squares
in \eqref{galois}, applied to the modular representation and
its tensor square, respectively. We then use Frobenius--Schur
indicators to show that every prime dividing a formal codegree
divides $\ell$.

Let $\mathcal S$ be the set of primes dividing $\ell=\ord(t)$.
For $n\ge1$, write
\[
 \varphi(n)=|(\ZZ/n\ZZ)^\times|,\qquad
 w(n)=\bigl|\{a^2:a\in(\ZZ/n\ZZ)^\times\}\bigr|.
\]
Thus $w(n)$ is the order of the subgroup of squares in
$(\ZZ/n\ZZ)^\times$. For each $\Gal(F/\QQ)$-orbit $O$ of
labels, let $n_O=\ord(t_i)$ for $i\in O$. By \eqref{galois},
this order is independent of $i$, since $a$ is prime to $\ell$.
Write $\widehat G$ for the character group of $G$.

\begin{samepage}
\begin{lemma}\label{conductor-bounds}
\leavevmode\par
\begin{enumerate}
\item We have
\begin{equation}\label{orbit-primes}
 \sum_{p\in\mathcal S}(p+1)\le 7r,\qquad
 \sum_{\substack{p\mid n_O\\p\ge5}}p\le \frac52|O|
 \quad\text{for every orbit $O$}.
\end{equation}
\item If $\chi\in\widehat G$ has conductor $m$, then
\begin{equation}\label{conductors}
 \varphi(m)\le 8r^4.
\end{equation}
\end{enumerate}
\end{lemma}
\end{samepage}

\begin{proof}
For coprime $m,n$, the Chinese remainder theorem identifies
units modulo $mn$ with pairs of units modulo $m$ and $n$.
A pair is a square if and only if both components are squares,
so $w(mn)=w(m)w(n)$.
Now suppose that $m\mid n$ and $\gcd(a,m)=1$.
By the Chinese remainder theorem, there exists an integer $b$
such that
\[
 b\equiv a\pmod m,\qquad
 b\equiv 1\pmod p
 \quad\text{for every prime $p\mid n$ with $p\nmid m$.}
\]
The first congruence ensures that $\gcd(b,m)=1$, while the
remaining congruences ensure that no other prime divisor of $n$
divides $b$. Thus $\gcd(b,n)=1$ and $b^2\equiv a^2\pmod m$.
Hence reduction modulo $m$ maps the subgroup of squares in
$(\ZZ/n\ZZ)^\times$ onto that in $(\ZZ/m\ZZ)^\times$,
so $w(m)\le w(n)$.

\textnormal{(i)} We use the orbit bound
$w(n_O)\le |O|$ from \cite[Lemma~2.2(a)]{CPS}.
For use also in \textnormal{(ii)}, we recall why the number
of distinct eigenvalues on $O$ is exactly $w(n_O)$.
Fix $i\in O$. As $\sigma$ runs through $\Gal(F/\QQ)$,
the exponent $a$ in $\sigma(\zeta_\ell)=\zeta_\ell^a$ runs
through $(\ZZ/\ell\ZZ)^\times$. Thus \eqref{galois} gives
\[
 \{t_j:j\in O\}
 =\{t_{\widehat\sigma(i)}:\sigma\in\Gal(F/\QQ)\}
 =\{t_i^{a^2}:a\in(\ZZ/\ell\ZZ)^\times\}.
\]
Since $t_i$ has order $n_O$, we have $t_i^{a^2}=t_i^{b^2}$
if and only if $a^2\equiv b^2\pmod{n_O}$.
As $n_O\mid\ell$, the surjectivity proved above shows that
the residues $a^2$ modulo $n_O$ run through all the squares
in $(\ZZ/n_O\ZZ)^\times$. Hence
\[
 w(n_O)=|\{t_j:j\in O\}|\le |O|.
\]
For $p\ge5$, we have $w(p)=(p-1)/2\ge2$ and $p\le\tfrac52 w(p)$.
Thus
\[
 \frac25\sum_{\substack{p\mid n_O\\p\ge5}}p
 \le\sum_{\substack{p\mid n_O\\p\ge5}}w(p)
 \le\prod_{\substack{p\mid n_O\\p\ge5}}w(p)
 \le w(n_O)\le |O|.
\]
The second inequality follows by induction from $x+y\le xy$
for $x,y\ge2$, and the third from multiplicativity and
$w(p)\le w(p^b)$ for $b\ge1$.

Every $p\in\mathcal S$ divides some $n_O$ since $\ell$ is
the least common multiple of the $n_O$. Using $p+1\le3w(p)$
for $p\ge5$, we obtain
\[
 \sum_{p\in\mathcal S}(p+1)
 \le 7+3\sum_O\sum_{\substack{p\mid n_O\\p\ge5}}w(p)
 \le 7+3\sum_O|O|=7+3r\le 7r,
\]
where $7$ accounts for $2$ and $3$ and the last inequality uses $r\ge2$.

\textnormal{(ii)} To apply the same count to a character of $G$,
we first realize it on the diagonal subgroup.
Let $V$ be the space of $\rho_{\calC}$ with
standard basis $\{e_i\}$. Identify $\sigma\in\Gal(F/\QQ)$ with
$\operatorname{diag}(a,a^{-1})$ when $\sigma(\zeta_\ell)=\zeta_\ell^a$.
By Lemma~\ref{galois-data}\textnormal{(iii)} and the row formula in \eqref{galois},
\[
 \sigma\cdot e_{\widehat\sigma(i)}
 =\sigma(s)s^{-1}e_{\widehat\sigma(i)}=\epsilon_\sigma(i)e_i,
 \qquad
 \sigma\cdot(e_{\widehat\sigma(i)}\otimes e_{\widehat\sigma(i)})
 =e_i\otimes e_i.
\]
Thus $\sigma$ fixes $e_0\otimes e_0$ precisely when
$\widehat\sigma(0)=0$, or equivalently when
$\sigma\circ\chi_0=\chi_0$.
Since the values $\chi_0([X_j])=d_j$ generate $K$, the stabilizer
is $\Gal(F/K)$. Thus $\Gal(F/\QQ)/\Gal(F/K)\simeq G$
acts simply transitively on the orbit of basis vectors,
whose span affords the regular representation of $G$.

Let $\chi\in\widehat G$ have conductor $m$ and regard it as a
character of the diagonal subgroup via Lemma~\ref{dirichlet-pullback}.
The regular representation contains $\chi$, so $\chi$ occurs in
the restriction of $V\otimes V$ to the diagonal subgroup.
Decomposing $V\otimes V$ into irreducible $\mathrm{SL}_2(\ZZ/\ell\ZZ)$-modules,
we see that the restriction of some summand $W$ contains $\chi$.

The Chinese remainder theorem expresses $\mathrm{SL}_2(\ZZ/\ell\ZZ)$
as a direct product over the maximal prime powers dividing the modulus.
Hence $W\simeq\bigotimes_{p\mid\ell} W_p$, where $W_p$ is
irreducible for the factor at the prime $p$.
Fix $p\mid\ell$. Let $p^b$ and $p^c$ be the largest powers of
$p$ dividing $\ell$ and $m$, respectively, allowing $c=0$.
The diagonal subgroup of $\mathrm{SL}_2(\ZZ/p^b\ZZ)$ acts only
on $W_p$, so the restriction of $\chi$ to it occurs on $W_p$.
Since reduction acts componentwise, this restriction factors
modulo $p^c$. If $c=0$, it is trivial. If $c>0$ and it
factored modulo $p^{c-1}$, then $\chi$ would factor modulo
$m/p$, contrary to the definition of $m$. Thus the local
conductor is $p^c$.

Put $\mathsf u=\left(\begin{smallmatrix}1&1\\0&1\end{smallmatrix}\right)$
and $\mathsf v=\left(\begin{smallmatrix}0&-1\\1&0\end{smallmatrix}\right)$.
Let $n$ be the order of $\mathsf u$ on $W_p$, so $n\mid p^b$.
For $a\in(\ZZ/p^b\ZZ)^\times$ we have
\[
 \operatorname{diag}(a,a^{-1})
 =\mathsf u^a\mathsf v\mathsf u^{a^{-1}}\mathsf v
  \mathsf u^a\mathsf v^{-1}.
\]
If $a\equiv1\pmod n$, then also $a^{-1}\equiv1\pmod n$, so
the right-hand side acts trivially on $W_p$, as for $a=1$.
Thus the restricted character factors modulo $n$, giving
$p^c\le n$ by minimality. Since $n$ is a power of $p$, we have
$p^c\mid n$.

Since $\mathsf u$ has finite order, it is diagonalizable.
Thus $n$ is the least common multiple of the eigenvalue orders.
These are powers of $p$, so some eigenvalue $\lambda$ has order $n$.
Conjugation by $\operatorname{diag}(a,a^{-1})$ takes $\mathsf u$
to $\mathsf u^{a^2}$, so $\lambda^{a^2}$ is also an eigenvalue.
As in \textnormal{(i)}, this gives $w(n)$ distinct eigenvalues.
Thus $w(p^c)\le w(n)\le\dim W_p$. Multiplying over $p\mid\ell$
gives $w(m)\le\dim W\le r^2$.

For any prime power $p^b$, the kernel of squaring on
$(\ZZ/p^b\ZZ)^\times$ has order $\varphi(p^b)/w(p^b)$.
Since $\gcd(x{-}1,x{+}1)\mid2$,
$x^2\equiv1\pmod{p^b}$ implies $x\equiv\pm1\pmod{p^b}$
for odd $p$ and $x\equiv\pm1\pmod{2^{b-1}}$ for $p=2$,
giving at most two and four solutions, respectively.
As $w(p^b)\ge2$ for $p\ge5$, the ratio
$\varphi(p^b)/w(p^b)^2$ is at most $4$, $2$ and $1$ for
$p=2$, $p=3$ and $p\ge5$, respectively. Multiplicativity gives
$\varphi(m)\le8w(m)^2\le8r^4$.
\end{proof}

It remains to relate primes dividing formal codegrees to
the orders of the $t_i$. For $k\ge1$, let $\nu_k(X)$ denote
the $k$-th Frobenius--Schur indicator of $X$
\cite[Definition~3.1]{NS1}. The common scalar $t_0$ cancels
in the ratios $t_a/t_b$ in the following formula.

\begin{lemma}[{\cite[Theorem~7.5]{NS2}}]
\label{indicator-formula}
For every simple object $X_i$ and integer $k\ge1$,
\[
 \nu_k(X_i)=D^{-1}\sum_{a,b}N_{ab}^i d_a d_b(t_a/t_b)^k.
\]
\end{lemma}

Since $D=f_i d_i^2$, every prime dividing $f_i$ also
divides $D$. By the Cauchy theorem \cite[Theorem~3.9]{BNRW}
and \cite[Theorem~7.7]{NS2}, such a prime divides $\ord(T)$
and hence $\ell$, since $T=t/t_0$.
For Lemma~\ref{badprimes} we need the more precise congruence
in part~\textnormal{(ii)} below.

Fix a label $j$ and put $w_k=(st^ks)_{0j}$ for $k\ge1$.
For a prime $p$, let $\ell_{p'}$ be the largest divisor of
$\ell$ coprime to $p$.

\begin{lemma}\label{indicator-congruence}
\leavevmode\par
\begin{enumerate}
\item For every integer $k\ge1$,
\begin{equation}\label{FS}
 f_j|w_k|^2=\sum_i\nu_k(X_i)\chi_j([X_i])\in\OO_F,
 \qquad f_j|w_1|^2=1.
\end{equation}
\item If $v_p(f_j)>0$, then for each prime $\mathfrak p$
of $\OO_F$ above $p$ there is a power $k=p^b>1$ with
\begin{equation}\label{cong}
 k\equiv1\pmod{\ell_{p'}},\qquad
 f_j|w_k|^2\equiv0\pmod{\mathfrak p}.
\end{equation}
\item If $v_p(f_i)>0$ for some label $i$, then $p\in\mathcal S$.
\end{enumerate}
\end{lemma}
\begin{proof}
\textnormal{(i)} Since $\chi_j$ is a ring homomorphism,
$\sum_i N_{ab}^i\chi_j([X_i])=\chi_j([X_a])\chi_j([X_b])$.
Substituting the formula for $\nu_k(X_i)$ from
Lemma~\ref{indicator-formula} and replacing $b$ by $b^*$, we obtain
\[
 \sum_i\nu_k(X_i)\chi_j([X_i])
 =\frac1D\left|\sum_a d_a\chi_j([X_a])t_a^k\right|^2
 =f_j|w_k|^2.
\]
The first equality uses $d_{b^*}=d_b\in\mathbb R$,
$t_{b^*}^{-k}=\overline{t_b^k}$ and
$\chi_j([X_{b^*}])=\overline{\chi_j([X_b])}$.
The second follows from $s_{0a}=d_a/\sqrt D$,
$s_{aj}=s_{0j}\chi_j([X_a])$ and $f_js_{0j}^2=1$.
Since $sts=t^{-1}st^{-1}$, we have $w_1=s_{0j}/(t_0t_j)$
and hence $f_j|w_1|^2=1$.

By \cite[Definition~3.1 and Theorem~5.1]{NS1}, $\nu_k(X_i)$
is the trace of the rotation operator on
$\operatorname{Hom}(\one,X_i^{\otimes k})$, and the $k$-th power
of this operator is the identity. Thus $\nu_k(X_i)$ is a sum
of $k$-th roots of unity and lies in $F$ by Lemma~\ref{indicator-formula}.
Each $\chi_j([X_i])=s_{ij}/s_{0j}$ lies in $F$ by
Lemma~\ref{galois-data}\textnormal{(i)} and is an algebraic
integer as an eigenvalue of an integral fusion matrix.
This proves \eqref{FS}.

\textnormal{(ii)} Fix $\mathfrak p$ above $p$ and take $k=p^b$,
where $b$ is a positive common multiple of $\varphi(\ell_{p'})$
and $[\OO_F/\mathfrak p:\mathbb F_p]$. By Euler's theorem,
$k\equiv1\pmod{\ell_{p'}}$. On the residue field
$\OO_F/\mathfrak p$, the Frobenius automorphism $x\mapsto x^p$
has order $[\OO_F/\mathfrak p:\mathbb F_p]$. This order divides
$b$, so the $b$-th iterate is the identity. Thus
$x^k=x^{p^b}=x$ for every $x\in\OO_F/\mathfrak p$.

Since $x^k-1=(x-1)^k$ in characteristic $p$, every $k$-th
root of unity reduces to $1$ at any prime of $F(\zeta_k)$ above
$\mathfrak p$. The trace of the rotation operator is therefore
congruent to the dimension of the space on which it acts.
Both are in $\OO_F$, so the congruence holds modulo
$\mathfrak p$ itself. We obtain
\[
 \nu_k(X_i)\equiv\dim\operatorname{Hom}(\one,X_i^{\otimes k})
 =\tau([X_i]^k)\pmod{\mathfrak p}.
\]
To evaluate the sum in \eqref{FS} modulo $\mathfrak p$, put
$V=\sum_i\chi_j([X_i])[X_i]$ in
$K_0(\calC)\otimes_\ZZ\OO_F$. Since
$\overline{\chi_j([X_i^*])}=\chi_j([X_i])$, this is the
central element associated to $\overline{\chi_j}$ in
\cite[Lemma~2.3 and Example~2.4]{Ostrik}. It acts by $f_j$
on that character and by zero on all others. Hence $V^2=f_jV$
in the complexified fusion ring and therefore over $\OO_F$.
Since $\tau(V)=1$, we obtain $\tau(V^k)=f_j^{k-1}$.

In the commutative ring $K_0(\calC)\otimes_\ZZ(\OO_F/\mathfrak p)$,
the $k$-th power map is additive and fixes the coefficients of $V$.
Thus $V^k=\sum_i\chi_j([X_i])[X_i]^k$ in this ring.
Applying $\tau$ and using \eqref{FS} and the trace congruence, we get
\[
 f_j|w_k|^2\equiv\sum_i\chi_j([X_i])\tau([X_i]^k)
 \equiv\tau(V^k)=f_j^{k-1}\equiv0\pmod{\mathfrak p},
\]
where the last congruence follows from $v_p(f_j)>0$ and $k>1$.

\textnormal{(iii)} Take $j=i$ and $k$ as in \textnormal{(ii)}.
If $p\nmid\ell$, then $k\equiv1\pmod\ell$, so $t^k=t$.
Hence $f_j|w_k|^2=f_j|w_1|^2=1$ by \eqref{FS}, contrary to \eqref{cong}.
\end{proof}

\section{Explicit dimension bounds}\label{sec:height}

In Lemma~\ref{codegree-mass} we computed the sum in
\eqref{mass} by taking the coefficient of $[\one]$ in the
normalized regular element of $\mathcal B$. We first use
another expression for this element to bound the norm of
$\FPdim(\mathcal B)$. We then return to \eqref{mass} to
bound $f_z=\FPdim(\calC)$.

\subsection{A bound for the norm}

We first transfer the restriction on the prime divisors of
$f_z$ to $\FPdim(\mathcal B)$. Its conjugates also control
the sizes of the units in \eqref{ratio}.

\begin{lemma}\label{centralizer-ratios}
\leavevmode\par
\begin{enumerate}
\item The algebraic integer $\FPdim(\mathcal B)$ divides
$\FPdim(\calC)$ in $\OO_K$. For each rational prime $p$,
the valuations of $\FPdim(\mathcal B)$ at the primes above $p$
have a common value $v_p(\FPdim(\mathcal B))$, which is zero
if $p\notin\mathcal S$.

\item For every $\sigma\in G$, we have
$\sigma(\FPdim(\mathcal B))\ge1$ and
\begin{equation}\label{L-ratios}
 \frac{\FPdim(\mathcal B)}{\sigma(\FPdim(\mathcal B))}
 =\frac{\sigma(x_z)}{x_z}
 =\FPdim(y_\sigma)\in\OO_K^\times.
\end{equation}

\item For every label $i$ and all $\sigma,\rho\in G$,
\[
 \frac{1}{\FPdim(\mathcal B)}
 \le\frac{\sigma(x_i)}{\rho(x_i)}
 \le\FPdim(\mathcal B).
\]
\end{enumerate}
\end{lemma}
\begin{proof}
\textnormal{(i)} Lemma~\ref{codegree-mass}\textnormal{(ii)}
expresses $f_z$ as $\FPdim(\mathcal E)\FPdim(\mathcal B)$,
where $\FPdim(\mathcal E)$ is a positive integer. Hence
$\FPdim(\mathcal B)\in K$.
Since each $\FPdim(X)$ is an algebraic integer, so is
$\FPdim(\mathcal B)=\sum_{X\in\operatorname{Irr}(\mathcal B)}\FPdim(X)^2$.
Hence $\FPdim(\mathcal B)$ divides $f_z=\FPdim(\calC)$ in $\OO_K$.
For every $\mathfrak p\mid p$, we have
\[
 v_{\mathfrak p}(\FPdim(\mathcal B))
 =v_p(f_z)-v_p(\FPdim(\mathcal E)).
\]
The right-hand side is independent of $\mathfrak p$.
If it is positive, then $v_p(f_z)>0$, so $p\in\mathcal S$
by Lemma~\ref{indicator-congruence}\textnormal{(iii)}.

\textnormal{(ii)} Since each $x_i$ is totally positive, applying
$\sigma$ to \eqref{mass} and \eqref{codegrees} gives
\[
 0<\frac{1}{\sigma(\FPdim(\mathcal B))}
 =\sum_{i\in A}\sigma(x_i)
 \le\sum_i\sigma(x_i)=1.
\]
Thus $\sigma(\FPdim(\mathcal B))\ge1$.
The first equality in \eqref{L-ratios} follows by applying
$\sigma$ to $x_z\FPdim(\mathcal B)=1/\FPdim(\mathcal E)\in\QQ$.
Since $\chi_z=\FPdim$, \eqref{ratio} gives
$\sigma(x_z)/x_z=\chi_z(y_\sigma)=\FPdim(y_\sigma)\in\OO_K^\times$.

\textnormal{(iii)} By \eqref{ratio}, there is a label $j$ with
$x_j=\rho(x_i)$. Put $\gamma=\sigma\rho^{-1}$.
Since $y_\gamma=[Y_\gamma\otimes Y_\gamma^*]$, \eqref{ratio}
and Lemma~\ref{modular-data}\textnormal{(ii)} give
\[
 \frac{\sigma(x_i)}{\rho(x_i)}
 =\frac{\gamma(x_j)}{x_j}
 =\chi_j(y_\gamma)
 =|\chi_j([Y_\gamma])|^2
 \le\FPdim(Y_\gamma)^2
 =\FPdim(y_\gamma).
\]
By \textnormal{(ii)},
$\FPdim(y_\gamma)=\FPdim(\mathcal B)/\gamma(\FPdim(\mathcal B))
\le\FPdim(\mathcal B)$.
Interchanging $\sigma$ and $\rho$ gives the lower bound.
\end{proof}

Put $H=\max\{1,d^{-1}\log\Nm_{K/\QQ}(\FPdim(\mathcal B))\}$.
By Lemma~\ref{centralizer-ratios}\textnormal{(ii)}, every term
in the sum below is nonnegative. Keeping only the term
corresponding to the identity gives
\[
 \log\FPdim(\mathcal B)
 \le\sum_{\sigma\in G}\log\sigma(\FPdim(\mathcal B))
 =\log\Nm_{K/\QQ}(\FPdim(\mathcal B))\le dH.
\]
Since $d\le r$, it suffices to bound $H$ in terms of $r$.

By the proof of Lemma~\ref{codegree-mass}\textnormal{(i)}, for each $i\notin A$
there is a $\sigma\in G$ with
$\FPdim(y_\sigma)-\chi_i(y_\sigma)\ne0$.
These differences will occur as denominators in the proof of
Proposition~\ref{height}. Both terms are units by \eqref{ratio},
so dividing by the second reduces the problem to estimating
the valuation of a unit minus $1$.

Applied directly to the quotient, \eqref{valuation-height}
gives a bound linear in $H$. To obtain a bound logarithmic
in $H$, we first find a unit of small height whose class
lies in the rational span of the classes of the quotients.

\begin{lemma}\label{unit-height}
Every nonzero $\QQ[G]$-submodule $M$ of $U\otimes_\ZZ\QQ$
contains the class of a nontorsion unit $\alpha$ satisfying
$h(\alpha)\le\varphi(m)\log2$, where $m$ is the conductor of
some character occurring in $M\otimes_\QQ\CC$.
\end{lemma}
\begin{proof}
Let $\chi$ be a character occurring in $M\otimes_\QQ\CC$.
It is nontrivial by Lemma~\ref{unit-characters}. Write
$a\ge2$ for its order and $m>1$ for its conductor.
By Lemma~\ref{dirichlet-pullback}\textnormal{(ii)}, the field
$E_0=K^{\ker\chi}$ has degree $a$ and lies in $\QQ(\zeta_m)$.
Choose a generator $g$ of the cyclic group
$\Gal(E_0/\QQ)\simeq G/\ker\chi$ of order $a$.
We use Leopoldt's construction of cyclotomic units
as described in \cite[\S IV.1, Proposition~IV~a and
Remark~IV~d]{Oriat}. To isolate the faithful characters
of this cyclic group, put
\[
 b=\Nm_{\QQ(\zeta_m)/E_0}(1-\zeta_m),\qquad
 \alpha=b^{\prod_{q\mid a,\ q\ {\rm prime}}(1-g^{a/q})}.
\]
Here the group ring acts multiplicatively, so that
$b^{1-g}=b/g(b)$. For $1\le v\le m$ with $\gcd(v,m)=1$,
the quotient $(1-\zeta_m^v)/(1-\zeta_m)$ is a geometric
sum in $\zeta_m$. Writing $\zeta_m$ as a power of $\zeta_m^v$
shows that the inverse is integral as well. Taking norms
to $E_0$ shows that the ratio of any two conjugates of $b$
is a unit. Since the coefficients of the group ring exponent
sum to zero, $\alpha$ is a product of such ratios.

Regard the logarithmic vector $(\log|\gamma(b)|)_{\gamma\in\Gal(E_0/\QQ)}$
as a function on $\Gal(E_0/\QQ)$ and pull it back along the
restriction map from $G$. Since $\gamma(g(b))=(\gamma g)(b)$,
$g$ acts on these functions by right translation.
On the component corresponding to a character $\chi'$ of
$\Gal(E_0/\QQ)$, the group ring exponent therefore acts by
\[
 \prod_{\substack{q\mid a\\q\ {\rm prime}}}
 \bigl(1-\chi'(g)^{a/q}\bigr).
\]
This scalar is nonzero exactly when $\chi'(g)$ has order $a$.
Indeed, every proper divisor of $a$ divides $a/q$ for some
prime $q\mid a$. Thus the logarithmic vector of $\alpha$ is supported
on the faithful characters of $\Gal(E_0/\QQ)$. Their pullbacks
to $G$ are precisely the Galois conjugates of $\chi$.
All occur in $M\otimes_\QQ\CC$, since $M$ is defined over
$\QQ$. By Lemmas~\ref{unit-lattice} and~\ref{unit-characters},
each occurs with multiplicity one in $U\otimes_\ZZ\CC$.
Hence $[\alpha]\in(M\otimes_\QQ\CC)\cap(U\otimes_\ZZ\QQ)=M$.

It remains to show that this class is nonzero and to bound
its height. Expanding the norm defining $b$ gives
\[
 \sum_{\gamma\in\Gal(E_0/\QQ)}
 \overline{\chi(\gamma)}\log|\gamma(b)|
 =
 \sum_{v\in(\ZZ/m\ZZ)^\times}
 \overline{\chi(v)}\log|1-\zeta_m^v|\ne0
\]
by \eqref{cyclotomic-log}, since the primitive character
modulo $m$ is nontrivial and even. The $\chi$-component of
the logarithmic vector of $b$ is therefore nonzero. As $\chi$
is faithful on $\Gal(E_0/\QQ)$, this component remains nonzero
for $\alpha$, proving that $\alpha$ is nontorsion.

Each conjugate of $b$ is a product of $\varphi(m)/a$ terms
of modulus at most $2$. Hence
\[
 \frac1a\sum_\gamma\log\max(1,|\gamma(b)|)
 \le\frac{\varphi(m)}a\log2.
\]
Since $b$ is a nonzero algebraic integer,
$\sum_\gamma\log|\gamma(b)|
=\log|\Nm_{E_0/\QQ}(b)|\ge0$.
Subtracting this nonnegative sum divided by $a$ from the
preceding average gives the average for $\gamma(b)^{-1}$,
so the same bound holds for the inverses. The exponent defining
$\alpha$ expands into at most
$\prod_{q\mid a,\ q\ {\rm prime}}2\le a$ signed terms.
Each contributes at most $(\varphi(m)/a)\log2$ to the height,
since every embedding of $E_0$ extends to exactly $d/a$
embeddings of $K$. Hence $h(\alpha)\le\varphi(m)\log2$.
\end{proof}

To use this unit we must pass from the rational span of
the given classes to the subgroup they generate.
The index below bounds the power needed to do so.

\begin{lemma}\label{unit-index}
Let $\Lambda\subseteq U$ be generated by classes of units
whose logarithmic vectors have all
coordinates of absolute value at most $2dH$.
Put $M=\QQ\Lambda$. Then
\begin{equation}\label{lattice-index}
 \iota=[M\cap U:\Lambda]
 \le(32d^2H+1)^d\le(33d^2H)^d.
\end{equation}
\end{lemma}
\begin{proof}
By Lemma~\ref{unit-lattice}, we identify $U$ with its image
under the logarithmic map. Suppose that the logarithmic vector
of a unit $u$ has sup norm less than $1/4$. Since $K$ is totally
real, we have $0<\sigma(u)^2<e^{1/2}<2$ for every $\sigma\in G$.
Hence
\[
 \bigl|\Nm_{K/\QQ}(u^2-1)\bigr|
 =\prod_{\sigma\in G}|\sigma(u)^2-1|<1.
\]
This norm is an integer, so it vanishes and $u=\pm1$.
Thus distinct points of $U$ are at least $1/4$ apart in the
sup norm.

Choose a basis of the real span of $\Lambda$ from the given
generators. Every $v\in M\cap U$ lies in this span.
Replacing its coefficients in this basis by their fractional
parts changes $v$ by an element of $\Lambda$. Since the basis
consists of at most $d-1$ vectors of sup norm at most $2dH$,
each coset of $\Lambda$ in $M\cap U$ has a representative of
sup norm at most $2dH(d-1)\le 2d^2H$.

Choose one such representative from each coset. The cubes of side $1/4$
centered at these representatives have disjoint interiors by
the separation estimate above. They all lie
in the cube $[-2d^2H-1/8,2d^2H+1/8]^d$. Comparing volumes gives
\[
 \iota\left(\frac14\right)^d
 \le\left(4d^2H+\frac14\right)^d.
\]
Thus $\iota\le(16d^2H+1)^d$, which implies \eqref{lattice-index}
since $d^2H\ge1$.
\end{proof}

We shall raise a unit to a power divisible by this index.
The next lemma explains why only the logarithm of the index
enters the estimate after we sum over the primes.

\begin{lemma}\label{valuation-powers}
Let $p$ be a rational prime and let $\beta\in\OO_K^\times$ be
a nontorsion unit such that $\beta\equiv1\pmod{\mathfrak p}$
for every $\mathfrak p\mid p$. Let $b$ be the least nonnegative
integer such that $p^b>d/(p-1)$, and put $\gamma=\beta^{p^b}$.
\begin{enumerate}
\item We have $p^b\le 2d$.

\item For every $\mathfrak p\mid p$, we have
$v_{\mathfrak p}(\gamma-1)>1/(p-1)$.

\item For every $\mathfrak p\mid p$ and every positive integer $q$,
\[
 v_{\mathfrak p}(\gamma^q-1)
 =v_{\mathfrak p}(\gamma-1)+v_p(q).
\]
\end{enumerate}
\end{lemma}

\begin{proof}
\textnormal{(i)} If $b=0$, then $p^b=1\le 2d$.
Otherwise, the minimality of $b$ gives $p^{b-1}\le d/(p-1)$,
so $p^b\le pd/(p-1)\le 2d$.

\textnormal{(ii)} Fix $\mathfrak p\mid p$. Since
$\beta\equiv1\pmod{\mathfrak p}$, we have
$v_{\mathfrak p}(\beta-1)\ge 1/e_{\mathfrak p}\ge 1/d$.
The identity $(1+X)^{p^b}=1+X^{p^b}$ in $\mathbb F_p[X]$
shows that $p$ divides $\binom{p^b}{j}$ for $1\le j<p^b$.
Thus in the expansion of $\gamma-1$ in powers of $\beta-1$,
every term except $(\beta-1)^{p^b}$ has valuation at least
$1+1/d$. It follows that
\[
 v_{\mathfrak p}(\gamma-1)
 \ge\min\left\{1+\frac1d,\frac{p^b}{d}\right\}
 >\frac1{p-1}.
\]

\textnormal{(iii)} Write $q=p^s m$ with $s=v_p(q)$ and $p\nmid m$.
Since $\gamma\equiv1\pmod{\mathfrak p}$, we have
$\sum_{j=0}^{m-1}\gamma^j\equiv m\not\equiv0\pmod{\mathfrak p}$.
Hence $v_{\mathfrak p}(\gamma^m-1)=v_{\mathfrak p}(\gamma-1)$.
For $a\in K^\times$ with $v_{\mathfrak p}(a)>1/(p-1)$,
we have $v_{\mathfrak p}(pa)=1+v_{\mathfrak p}(a)
<p\,v_{\mathfrak p}(a)=v_{\mathfrak p}(a^p)$.
For $2\le j<p$, the term $\binom{p}{j}a^j$ has valuation
at least $1+jv_{\mathfrak p}(a)$, since $p$ divides $\binom{p}{j}$.
Thus $pa$ is the unique term of least valuation in
$(1+a)^p-1$, and hence
\[
 v_{\mathfrak p}\bigl((1+a)^p-1\bigr)=1+v_{\mathfrak p}(a).
\]
By \textnormal{(ii)}, $v_{\mathfrak p}(\gamma^m-1)>1/(p-1)$.
Starting with $a=\gamma^m-1$ and applying this identity $s$
times gives $v_{\mathfrak p}(\gamma^q-1)
=v_{\mathfrak p}(\gamma-1)+s$, as required.
\end{proof}

For a fixed $i\notin A$ and a prime $\mathfrak p$ above $p$,
we minimize the valuation of $\FPdim(y_\sigma)-\chi_i(y_\sigma)$
over $\sigma$. The minimum is independent of $\mathfrak p$,
which allows us to average over all primes above $p$.

\begin{samepage}
\begin{lemma}\label{ratio-valuations}
Fix a label $i\notin A$.
\begin{enumerate}
\item For each rational prime $p$, the minimum
\[
 \delta_p(i)=\min_{\sigma\in G}
 v_{\mathfrak p}\bigl(\FPdim(y_\sigma)-\chi_i(y_\sigma)\bigr)
\]
is finite and independent of the choice of $\mathfrak p\mid p$.

\item We have
\[
 \sum_{p\in\mathcal S}\delta_p(i)\log p
 \le (112r^6+7r+1)\log2+d\log(33d^2H).
\]
\end{enumerate}
\end{lemma}
\end{samepage}
\begin{proof}
\textnormal{(i)} For $\sigma\in G$, put
\[
 \xi_\sigma=\frac{\sigma(x_z/x_i)}{x_z/x_i}
 =\frac{\FPdim(y_\sigma)}{\chi_i(y_\sigma)}\in\OO_K^\times,
\]
where the second equality follows from \eqref{ratio}.
Since $\FPdim(y_\sigma)-\chi_i(y_\sigma)
=\chi_i(y_\sigma)(\xi_\sigma-1)$ and $\chi_i(y_\sigma)$ is a unit,
\[
 \delta_p(i)=\min_{\sigma\in G}v_{\mathfrak p}(\xi_\sigma-1).
\]
As $x_z/x_i\notin\QQ$, some $\xi_\sigma$ differs from $1$,
so the minimum is finite.

Let $\Gamma$ be the subgroup of $\OO_K^\times$ generated by the
$\xi_\sigma$. The units satisfying $v_{\mathfrak p}(u-1)\ge\delta_p(i)$
are closed under products and inverses. Thus the minimum is unchanged when taken
over all $u\in\Gamma$.
For $\rho,\sigma\in G$ we have
$\rho(\xi_\sigma)=\xi_{\rho\sigma}/\xi_\rho$, so $G$ preserves
$\Gamma$. Since $G$ acts transitively on the primes above $p$
and $v_{\rho(\mathfrak p)}(\rho(u)-1)=v_{\mathfrak p}(u-1)$,
the minimum is independent of $\mathfrak p$.

\textnormal{(ii)} Let $\Lambda$ be the image of $\Gamma$ in
$U=\OO_K^\times/\{\pm1\}$ and put $M=\QQ\Lambda$.
The units $\xi_\sigma$ are totally positive and at least one
differs from $1$. Hence $M$ is a nonzero $\QQ[G]$-submodule
of $U\otimes_\ZZ\QQ$. For $\rho,\sigma\in G$, we have
\[
 \rho(\xi_\sigma)=\frac{\rho\sigma(x_z)}{\rho(x_z)}
                  \frac{\rho(x_i)}{\rho\sigma(x_i)}.
\]
By Lemma~\ref{centralizer-ratios}\textnormal{(iii)}, both factors
lie between $1/\FPdim(\mathcal B)$ and $\FPdim(\mathcal B)$.
Thus $|\log\rho(\xi_\sigma)|\le 2\log\FPdim(\mathcal B)\le 2dH$,
so Lemma~\ref{unit-index} gives
$\iota=[M\cap U:\Lambda]\le(33d^2H)^d$.

To estimate $\delta_p(i)$, we now choose a unit whose height
is bounded independently of $H$. By Lemma~\ref{unit-height}
and \eqref{conductors}, there is a nontorsion unit $\alpha$
with $[\alpha]\in M$ and $h(\alpha)\le8r^4\log2$.
We use the same $\alpha$ for every $p$.

Fix $p\in\mathcal S$. Choose $\rho\in G$ as in
Lemma~\ref{frobenius-lift} and put
$\beta=\alpha^p/\rho(\alpha)$. Then $\beta\equiv1\pmod{\mathfrak p}$
for every $\mathfrak p\mid p$. Moreover, $\beta$ is nontorsion,
since otherwise $\alpha^p=\pm\rho(\alpha)$ would imply
$p\,h(\alpha)=h(\alpha)$, whereas $h(\alpha)>0$ by
Lemma~\ref{unit-lattice}.

Let $\gamma=\beta^{p^b}$ be as in Lemma~\ref{valuation-powers}.
Since $M$ is stable under $G$, we have $[\gamma]\in M\cap U$
and hence $[\gamma^\iota]\in\Lambda$. Thus either
$\gamma^\iota$ or $-\gamma^\iota$ belongs to $\Gamma$,
so $\gamma^{2\iota}\in\Gamma$. By part~\textnormal{(i)} above and
Lemma~\ref{valuation-powers}\textnormal{(iii)}, for every $\mathfrak p\mid p$,
\[
 \delta_p(i)\le v_{\mathfrak p}(\gamma^{2\iota}-1)
 =v_{\mathfrak p}(\gamma-1)+v_p(2\iota).
\]
Since $p^b\le2d$ by Lemma~\ref{valuation-powers}\textnormal{(i)},
Lemma~\ref{unit-inequalities}\textnormal{(i)} gives
\[
 h(\gamma)=p^b h(\beta)
 \le p^b\bigl(p\,h(\alpha)+h(\rho(\alpha))\bigr)
 \le 2d(p+1)h(\alpha).
\]
Averaging the valuation inequality over $\mathfrak p\mid p$
with weights $e_{\mathfrak p}f_{\mathfrak p}/d$ and applying
\eqref{valuation-height} to $\gamma$ gives
\[
 \delta_p(i)\log p
 \le 2d(p+1)h(\alpha)+\log2+v_p(2\iota)\log p.
\]

The index $\iota$ is independent of $p$, so
$\sum_{p\in\mathcal S}v_p(2\iota)\log p\le\log(2\iota)$.
Summing over $p\in\mathcal S$ and using \eqref{orbit-primes},
we obtain
\[
 \sum_{p\in\mathcal S}\delta_p(i)\log p
 \le 2d\cdot 7r\cdot 8r^4\log2+7r\log2+\log(2\iota).
\]
The assertion follows from $d\le r$ and \eqref{lattice-index}.
\end{proof}

We can now estimate the coefficient of $[\one]$ in the
normalized regular element of $\mathcal B$ prime by prime.
For each prime we write this element as a product with
denominator valuations given by Lemma~\ref{ratio-valuations}.

\begin{prop}\label{height}
We have $H+\log r\le90r^7$.
\end{prop}
\begin{proof}
Fix $p\in\mathcal S$ and $\mathfrak p\mid p$.
Recall from the proof of Lemma~\ref{codegree-mass}\textnormal{(i)} that
$\chi_j$ takes the value $1$ on
$R_{\mathcal B}/\FPdim(\mathcal B)$ for $j\in A$ and
the value $0$ otherwise.
For each $i\notin A$, choose $\sigma_i\in G$ attaining the
minimum $\delta_p(i)$ in Lemma~\ref{ratio-valuations}\textnormal{(i)}.
Since the minima are finite, we may form the product
\[
 \prod_{i\notin A}
 \frac{y_{\sigma_i}-\chi_i(y_{\sigma_i})[\one]}
      {\FPdim(y_{\sigma_i})-\chi_i(y_{\sigma_i})}.
\]
For $j\in A$, we have $x_j/x_z\in\QQ$, so \eqref{ratio} gives
$\chi_j(y_\sigma)=\FPdim(y_\sigma)$ for every $\sigma\in G$.
Thus $\chi_j$ takes the value $1$ on the product.
For $j\notin A$, the factor indexed by $j$ vanishes under
$\chi_j$. The product has coefficients in $K$ by \eqref{ratio}.
Since the characters separate the elements of the complexified
fusion ring, the product equals
$R_{\mathcal B}/\FPdim(\mathcal B)$.

The fusion coefficients are integers and
$\chi_i(y_{\sigma_i})$ is a unit in $\OO_K$ by \eqref{ratio}.
Thus the product of the numerators has coefficients in $\OO_K$.
Since the $i$-th denominator has valuation $\delta_p(i)$,
the coefficient $1/\FPdim(\mathcal B)$ has valuation at least
$-\sum_{i\notin A}\delta_p(i)$. Equivalently,
\[
 v_p(\FPdim(\mathcal B))\le\sum_{i\notin A}\delta_p(i).
\]
By Lemma~\ref{centralizer-ratios}\textnormal{(i)} and \eqref{norm},
\begin{equation}\label{heightlocal}
 \frac1d\log\Nm_{K/\QQ}(\FPdim(\mathcal B))
 =\sum_{p\in\mathcal S}v_p(\FPdim(\mathcal B))\log p
 \le\sum_{i\notin A}\sum_{p\in\mathcal S}\delta_p(i)\log p.
\end{equation}
If $H=1$, the assertion follows from $1+\log r\le r$.
Suppose $H>1$, so the left-hand side of \eqref{heightlocal}
equals $H$. Since $z\in A$, the outer sum has at most $r-1$
terms. Applying Lemma~\ref{ratio-valuations}\textnormal{(ii)}
to each inner sum and using $d\le r$, we obtain
\[
 H\le(112r^7+7r^2+r)\log2+r^2\log(33r^2H)
 \le78r^7+r^2\log(8448r^2H).
\]
Here $112\log2<78$, $7r^2+r\le8r^2$ and $8448=33\cdot2^8$.
Applying $\log x\le x$ to $x=H/(10r^2)$ gives
$\log(8448r^2H)\le H/(10r^2)+\log(84480r^4)$.
Since $\log(84480r^4)\le r^5$ for $r\ge2$, we obtain
$H\le79r^7+H/10$, whence $H\le790r^7/9$.
Adding $\log r\le r^7$ gives $H+\log r<90r^7$.
\end{proof}

\begin{cor}\label{centralizer-bound}
The M\"uger centralizer $\mathcal B=\mathcal E'$ satisfies
\[
 \FPdim(\mathcal B)\le\exp(90r^8).
\]
\end{cor}
\begin{proof}
As observed after Lemma~\ref{centralizer-ratios}, we have
$\log\FPdim(\mathcal B)\le dH$. Proposition~\ref{height} and
$d\le r$ give $dH\le90r^8$.
\end{proof}

\subsection{A sum of unit fractions}

It remains to bound $f_z=\FPdim(\calC)$. We shall write the
$f_i$ for $i\in A$ as integer multiples of a common factor.
Applying \eqref{mass} will give a sum of unit fractions whose
denominator in lowest terms is at most $e^H$.

For the estimates in Section~\ref{sec:conclusion} we also
need the norms of the individual codegrees. For each label $i$, put
$h_i=d^{-1}\log\Nm_{K/\QQ}(f_i)=\sum_p v_p(f_i)\log p$.
The last equality follows from \eqref{norm}, since the
valuations of $f_i$ above each $p$ have a common value.

For $i\in A$, the ratios $f_i/f_z$ are positive rational
numbers. Clearing their denominators and dividing the resulting
integers by their greatest common divisor gives a unique
expression
\[
 f_i=\kappa c_i\quad(i\in A),\qquad
 \kappa\in K_{>0},\quad c_i\in\ZZ_{>0},\quad
 \gcd_{i\in A}c_i=1.
\]

\begin{lemma}\label{integer-reduction}
Write $u=\sum_{i\in A}1/c_i=a/b$ in lowest terms, with $a,b>0$.
\begin{enumerate}
\item Both $\kappa$ and $\FPdim(\mathcal B)/b$ lie in $\OO_K$,
and $u=\kappa/\FPdim(\mathcal B)$.

\item We have
\begin{equation}\label{reduce}
\begin{aligned}
 \log b&\le H, & 0<\sigma(\kappa)&\le r e^{dH}
    &&(\sigma\in G),\\
 h_i&\le\log c_i+H+\log r, & v_p(c_i)&\le v_p(f_i)
    &&(i\in A,\ p\text{ prime}).
\end{aligned}
\end{equation}

\item For every label $i$ and every $\sigma\in G$,
\begin{equation}\label{bounds}
 e^{-h_i-dH}\le\sigma(x_i)\le e^{dH-h_i}.
\end{equation}
\end{enumerate}
\end{lemma}

\begin{proof}
\textnormal{(i)} Since $\gcd_{i\in A}c_i=1$, B\'ezout's identity
expresses $\kappa$ as an integer linear combination of the
algebraic integers $f_i=\kappa c_i$ with $i\in A$.
By \eqref{mass}, $u=\kappa\sum_{i\in A}x_i=\kappa/\FPdim(\mathcal B)$.
Choose $m,n\in\ZZ$ with $ma+nb=1$. Then
$\FPdim(\mathcal B)/b=m\kappa+n\FPdim(\mathcal B)\in\OO_K$.

\textnormal{(ii)} By Lemma~\ref{centralizer-ratios}\textnormal{(ii)},
all conjugates of $\FPdim(\mathcal B)$ are at least one.
Thus $\FPdim(\mathcal B)/b$ has positive integral norm
by \textnormal{(i)}, so
$b^d\le\Nm_{K/\QQ}(\FPdim(\mathcal B))\le e^{dH}$.
This proves $\log b\le H$. Each conjugate of $\FPdim(\mathcal B)$
is at most the norm, since all the other conjugates are at least one.
Since $0<u\le |A|\le r$, we obtain
$0<\sigma(\kappa)=u\,\sigma(\FPdim(\mathcal B))\le r e^{dH}$.

For $i\in A$, taking norms in $f_i=c_i u\FPdim(\mathcal B)$ gives
\[
 h_i=\log c_i+\log u+\frac1d\log\Nm_{K/\QQ}(\FPdim(\mathcal B))
 \le\log c_i+H+\log r.
\]
For any $\mathfrak p\mid p$, we have
$v_p(f_i)-v_p(c_i)=v_{\mathfrak p}(\kappa)\ge0$
by \textnormal{(i)}.

\textnormal{(iii)} Fix a label $i$ and $\sigma\in G$.
Since $x_i=1/f_i$, the geometric mean of $\rho(x_i)$ over
$\rho\in G$ is $\Nm_{K/\QQ}(f_i)^{-1/d}=e^{-h_i}$.
Taking geometric means over $\rho$ in
Lemma~\ref{centralizer-ratios}\textnormal{(iii)} and using
$\FPdim(\mathcal B)\le e^{dH}$, we obtain
\[
 e^{-h_i-dH}\le\frac{e^{-h_i}}{\FPdim(\mathcal B)}
 \le\sigma(x_i)\le e^{-h_i}\FPdim(\mathcal B)
 \le e^{dH-h_i}.\qedhere
\]
\end{proof}

\begin{proof}[Proof of Theorem~\ref{refined}]
\textnormal{(i)} This is Corollary~\ref{centralizer-bound}.

\textnormal{(ii)} For a bound in terms of the rank alone,
it would suffice to use $|A|\le r$. To obtain the refinement,
we count only the distinct denominators. By
Proposition~\ref{module-equivalence}, the labels
in $A$ correspond bijectively to the simple classes of $\mathcal E$.
If $i$ corresponds to $Y$, then \eqref{simple-codegrees} gives
$\kappa c_i=\FPdim(\calC)/\FPdim(Y)^2$.
Thus the $c_i$ take exactly $k$ distinct values, say
$c'_1<\cdots<c'_k$. For $1\le j\le k$, we have
\[
 \frac{1}{b\prod_{\nu<j}c'_\nu}
 \le u-\sum_{\substack{i\in A\\ c_i<c'_j}}\frac1{c_i}
 =\sum_{\substack{i\in A\\ c_i\ge c'_j}}\frac1{c_i}
 \le\frac{r}{c'_j}.
\]
For the lower bound, one factor $c'_\nu$ clears all the
terms with that denominator, regardless of their multiplicity.
Thus multiplication by $b\prod_{\nu<j}c'_\nu$ makes the positive
remainder an integer. For the upper bound, at most $r$ terms
remain, each at most $1/c'_j$.
Taking logarithms and using $\log b\le H$ from \eqref{reduce},
we obtain
\[
 \log c'_j\le H+\log r+\sum_{\nu<j}\log c'_\nu
 \le 2^{j-1}(H+\log r).
\]
The second inequality follows by induction on $j$, since
$1+\sum_{\nu=1}^{j-1}2^{\nu-1}=2^{j-1}$.

Since $z\in A$, $\kappa>0$ and $f_z=\max_i f_i$, we have
$\FPdim(\calC)=f_z=\kappa c'_k$. By \eqref{reduce},
$\log\kappa\le dH+\log r\le d(H+\log r)$.
Combining these bounds with Proposition~\ref{height} and $d\le r$,
we obtain
\[
 \log\FPdim(\calC)=\log\kappa+\log c'_k
 \le (2^{k-1}+d)(H+\log r)
 \le 90r^7(2^{k-1}+r).
\]
\end{proof}

\begin{proof}[Proof of Theorem~\ref{main}\textnormal{(i)}]
With $k$ as in Theorem~\ref{refined}\textnormal{(ii)},
Proposition~\ref{module-equivalence}
gives $k\le|A|\le r$.
Since $r\le2^{r-1}$ for $r\ge2$, we have $2^{k-1}+r\le2^r$.
Theorem~\ref{refined}\textnormal{(ii)} now gives \eqref{explicit}.
\end{proof}

\section{The uniform asymptotic bound}\label{sec:conclusion}

In the proof of Theorem~\ref{refined}\textnormal{(ii)}, the bound
for $\log c'_j$ doubles with each new denominator. For the
uniform estimate it
suffices to show that the number of powers of two $R$ with
$r^{100}\le R<\max_{j\in A}\log c_j$ is $o(r)$.
Indeed, this gives $\max_{j\in A}\log c_j\le r^{100}2^{o(r)}$,
while $\log\kappa\le90r^8$ by \eqref{reduce} and
Proposition~\ref{height}.

For each such $R$, the tail
$\sum_{\log c_j>R}1/c_j=u-\sum_{\log c_j\le R}1/c_j$
is positive and at most $r e^{-R}$. Evertse's inequality
will give a lower bound after we clear denominators.
Its dependence on the prime divisors of the common denominator
leads us to estimate the contribution of large primes first.

\subsection{Large prime divisors}

For $i\in A$ with $\log c_i\le R$, \eqref{reduce} gives
$v_p(c_i)\le v_p(f_i)$ and $h_i\le R+H+\log r$.
If $R\ge r^{100}$, then $H+\log r\le90r^7\le0.1R$ by
Proposition~\ref{height}. It therefore suffices to consider
codegrees with $h_i\le1.1R$. For a prime $p$ and a power of
two $R\ge r^{100}$, put
\[
 M_p(R)=\max\bigl(\{v_p(f_i)\log p:h_i\le1.1R\}\cup\{0\}\bigr).
\]
The value of $h_i$ is constant on each $\Gal(F/\QQ)$-orbit
$O$ by \eqref{ratio} and the definition of the norm.
Denote this value by $h_O$ and recall that $n_O$ is the common
order of the $t_i$ for $i\in O$.

The maximum defining $M_p(R)$ involves all labels with
$h_i\le1.1R$. To sum over $p$, we bound it in terms of
just the orbits for which $p\mid n_O$, so that the second
inequality in \eqref{orbit-primes} applies.

\begin{samepage}
\begin{lemma}\label{badprimes}
\leavevmode\par
\begin{enumerate}
\item Let $p$ be a prime and $R\ge r^{100}$ a power of two.
Let $J$ be the union of the orbits $O$ with $p\mid n_O$ and
$h_O\le7R$. Then
\[
 M_p(R)\le 2\sum_{O\subseteq J}h_O.
\]

\item For every real $P\ge5$,
\begin{equation}\label{prime-sum}
 \sum_{\substack{R\ {\rm a\ power\ of}\ 2\\R\ge r^{100}}}
 \frac1R\sum_{p>P}M_p(R)\le\frac{70r}{P}.
\end{equation}
\end{enumerate}
\end{lemma}
\end{samepage}

\begin{proof}
\textnormal{(i)} Choose one codegree from each orbit $O\subseteq J$
and let $\Pi$ be their product, with $\Pi=1$ if $J=\varnothing$.
By \eqref{ratio}, the quotient of any two codegrees in the same
orbit is a unit. Hence $\Pi/f_i\in\OO_K$ for every $i\in J$.

Suppose that the inequality fails. Then $M_p(R)>0$, so there
is a label $j$ with $h_j\le1.1R$ and $v_p(f_j)\log p=M_p(R)$.
Since $0\le v_p(f_i)\log p\le h_i$ for every $i$, we have
\[
 2v_p(\Pi)\log p
 \le\frac2d\log\Nm_{K/\QQ}(\Pi)
 =2\sum_{O\subseteq J}h_O
 <v_p(f_j)\log p\le h_j.
\]
Fix a prime $\mathfrak p$ of $\OO_F$ above $p$ and write
$w_m=(st^ms)_{0j}$. Since $v_p(f_j)>0$,
Lemma~\ref{indicator-congruence}\textnormal{(ii)} gives a power
$k$ of $p$ satisfying \eqref{cong}.
Let $t'$ be obtained from $t$ by replacing $t_i$ by $t_i^k$
for $i\in J$ and leaving the other entries unchanged.
Put $w'=(st's)_{0j}$.
In $w'-w_1$ the factor $\Pi$ clears the denominators.
In $w_k-w'$ only terms with $h_i>7R$ can contribute.
The first property gives a congruence at $\mathfrak p$,
and the second gives an estimate under every embedding
of $F$ into $\CC$.

The identity $s_{0i}s_{ij}=\chi_i([X_j])/f_i$ and the
integrality of the character values give
\[
 \Pi(w'-w_1)=\sum_{i\in J}
 \frac{\Pi}{f_i}\chi_i([X_j])(t_i^k-t_i)\in\OO_F.
\]
Since $s_{0j}^2=1/f_j$, the real number $1/(\Pi s_{0j})$ has
$\mathfrak p$-adic valuation $\tfrac12v_p(f_j)-v_p(\Pi)>0$.
Both $\Pi(w'-w_1)$ and its complex conjugate are integral.
Multiplying each by this real number and using
$w_1/s_{0j}=(t_0t_j)^{-1}$ gives
\[
 \frac{w'}{s_{0j}}\equiv(t_0t_j)^{-1}\pmod{\mathfrak p},
 \qquad
 \frac{\overline{w'}}{s_{0j}}\equiv t_0t_j\pmod{\mathfrak p}.
\]
Thus $f_j|w'|^2\equiv1\pmod{\mathfrak p}$. By \eqref{cong},
$f_j(|w_k|^2-|w'|^2)\equiv-1\pmod{\mathfrak p}$.
In particular, $|w_k|^2-|w'|^2$ is nonzero.

Since its square is $f_j$, the element $1/s_{0j}$ is integral.
Hence
$\Pi w'/s_{0j}=\Pi/(t_0t_j)+\Pi(w'-w_1)/s_{0j}\in\OO_F$.
It follows from \eqref{FS} that
\[
 \alpha=\Pi^2 f_j\bigl(|w_k|^2-|w'|^2\bigr)
 =\Pi^2 f_j|w_k|^2-\left|\frac{\Pi w'}{s_{0j}}\right|^2
 \in\OO_F\setminus\{0\}.
\]
Since $k\equiv1\pmod{\ell_{p'}}$, we have $t_i^k=t_i$ whenever
$p\nmid\ord(t_i)$. Thus, by the choice of $J$,
\[
 w_k-w'=\sum_{\substack{i:\,p\mid\ord(t_i)\\h_i>7R}}
 s_{0i}s_{ij}(t_i^k-t_i).
\]
Fix $\sigma\in\Gal(F/\QQ)$. By Lemma~\ref{galois-data}\textnormal{(ii)},
$\sigma(s)$ is unitary. Thus $|\sigma(s_{ij})|\le1$, and
\eqref{bounds} gives $|\sigma(s_{0i})|=\sqrt{\sigma(x_i)}
\le e^{(dH-h_i)/2}$. Since $|\sigma(t_i^k-t_i)|\le2$,
we obtain $|\sigma(w_k-w')|\le2r e^{(dH-7R)/2}$.
The matrices $\sigma(st^ks)$ and $\sigma(st's)$ are also
unitary, so $|\sigma(w_k)|,|\sigma(w')|\le1$.
As $F/\QQ$ is abelian, $\sigma$ commutes with complex
conjugation. Hence
\[
 \bigl|\sigma(|w_k|^2-|w'|^2)\bigr|
 \le2|\sigma(w_k-w')|\le4r e^{(dH-7R)/2}.
\]

We can now compare this upper bound with the nonzero
integer $|\Nm_{F/\QQ}(\alpha)|$. Each embedding of $K$
extends to $[F:K]$ embeddings of $F$,
so the geometric mean of the conjugates of $\Pi^2 f_j$ is
$\Nm_{K/\QQ}(\Pi^2 f_j)^{1/d}$. Taking norms and using the
definition of $h_i$, we obtain
\[
 1\le |\Nm_{F/\QQ}(\alpha)|^{1/[F:\QQ]}
 \le 4r\exp\!\left(2\sum_{O\subseteq J}h_O+h_j
                   +\frac{dH-7R}{2}\right).
\]
Since $2\sum_{O\subseteq J}h_O<h_j\le1.1R$, the right-hand
side is at most $4r e^{dH/2-1.3R}$.
Proposition~\ref{height} and $d\le r$ give $dH\le90r^8$.
Hence $\log(4r)+dH/2\le\log(4r)+45r^8<R$ for $r\ge2$ and
$R\ge r^{100}$, so the upper bound is less than one, a contradiction.

\textnormal{(ii)} Let $R$ run over the powers of two with
$R\ge r^{100}$. Summing \textnormal{(i)} and grouping the
nonnegative terms by orbit gives
\[
 \sum_R\frac1R\sum_{p>P}M_p(R)
 \le\sum_O\#\{p>P:p\mid n_O\}
 \sum_{R:\,7R\ge h_O}\frac{2h_O}{R}.
\]
For each $O$, the sum over $R$ is at most $28$, since its first
term is at most $14$ and each subsequent term is half the
preceding one. Moreover, by \eqref{orbit-primes},
\[
 \#\{p>P:p\mid n_O\}
 \le\frac1P\sum_{\substack{p>P\\p\mid n_O}}p
 \le\frac{5|O|}{2P}.
\]
Thus the left-hand side of \eqref{prime-sum} is at most
$(70/P)\sum_O|O|=70r/P$.
\end{proof}

\subsection{Evertse's inequality and the uniform bound}

For a nonzero integer $a$ and $P\ge1$, put
$a_{>P}=\prod_{p>P}p^{v_p(a)}$. When we clear denominators
in the tail sum, we shall estimate this part of the common
denominator using Lemma~\ref{badprimes} for the $c_j$ and
\eqref{reduce} for $b$. This is the part that occurs in
the following form of Evertse's inequality.

\begin{lemma}[{\cite[Theorem~2]{Evertse}}]\label{integer-sums}
Fix integers $n,P\ge1$ and a real number $\eta>0$.
There is a constant $C=C(n,P,\eta)>0$ such that the following
holds for $1\le k\le n$. If $a_1,\ldots,a_k$ are integers
with no nonempty vanishing subsum and $M=\max_j|a_j|$, then
\begin{equation}\label{evertse}
 \frac{|\sum_j a_j|}{M}\prod_j(a_j)_{>P}\ge C M^{-\eta}.
\end{equation}
\end{lemma}

\begin{proof}
For $k=1$, \eqref{evertse} holds with $C_1=1$, since
$(a_1)_{>P}\ge1\ge M^{-\eta}$. For $2\le k\le n$, apply
\cite[Theorem~2]{Evertse} to $(a_1,\ldots,a_k)$ over $\QQ$ with
$S=\{\infty\}\cup\{p:p\le P\}$, $T=\{\infty\}$ and exponent $\eta$.
The assumption that no nonempty subsum vanishes is
Evertse's condition~(13). Since our vector has $k$ coordinates,
the parameter $n$ in his theorem is $k-1$. The maximum norm
of the vector is $M$, and
\[
 \prod_{v\in S}|a|_v
 =|a|\prod_{p\le P}p^{-v_p(a)}=a_{>P}
 \qquad(a\in\ZZ\setminus\{0\}).
\]
Thus Evertse's inequality~(14) gives
$|\sum_j a_j|\prod_j(a_j)_{>P}\ge C_k M^{1-\eta}$ for some
$C_k>0$ depending only on $k,P,\eta$. Dividing by $M$ and
taking $C=\min_{1\le k\le n}C_k$ gives \eqref{evertse}.
\end{proof}

Recall that $u=\sum_{j\in A}1/c_j=a/b$ in lowest terms, as in
Lemma~\ref{integer-reduction}. Write $\lambda_j=\log c_j$ for
$j\in A$. Since $z\in A$, $f_z=\max_i f_i$ and
$f_j=\kappa c_j$ for $j\in A$, we have
$\lambda_z=\max_{j\in A}\lambda_j$.
Fix an integer $n\ge5$ and set $P=560n^2$. With this choice
the contribution of \eqref{prime-sum} to our final count
will be $8n\cdot70r/P=r/n$.
For each power of two $R\ge r^{100}$, let
\[
 I_R=\{j\in A:\lambda_j\le R/n\},\qquad
 J_R=\{j\in A:R/n<\lambda_j\le R\}.
\]
We combine $u$ and the terms $-1/c_j$ for $j\in I_R$ into
one fraction. Its denominator in lowest terms divides
$b\prod_{j\in I_R}c_j$. Keeping the terms indexed by $J_R$
separate leaves $1+|J_R|$ terms. If $|J_R|<n$, the constant
in Lemma~\ref{integer-sums} is therefore independent of $r$
for fixed $n$ and $\eta$.

\begin{lemma}\label{powers-of-two}
For $r$ sufficiently large in terms of $n$, every power of two
$R$ with $r^{100}\le R<\lambda_z$ satisfies at least one of
the inequalities
\[
 \sum_{j\in I_R}\lambda_j>R/8,\qquad
 |J_R|\ge n,\qquad
 \sum_{p>P}M_p(R)>R/(8n).
\]
\end{lemma}
\begin{proof}
Suppose that for some such $R$ all three inequalities fail.
Write $a_R/b_R=u-\sum_{j\in I_R}1/c_j$ in lowest terms with
$b_R>0$. Since $R<\lambda_z$, we have
\begin{equation}\label{tail-sum}
 0<\frac{a_R}{b_R}-\sum_{j\in J_R}\frac1{c_j}
 =\sum_{\substack{j\in A\\\lambda_j>R}}\frac1{c_j}
 \le r e^{-R}.
\end{equation}

Let $Q$ be the least common multiple of $b$ and the $c_j$
with $j\in I_R\cup J_R$. Since $Q$ and $b\prod_{j\in I_R}c_j$
each clear the denominators in $u-\sum_{j\in I_R}1/c_j$,
$b_R$ divides both. Moreover, $Q\mid b\prod_{j\in I_R\cup J_R}c_j$.
For sufficiently large $r$, Proposition~\ref{height} gives
$H+\log r\le90r^7\le r^{100}/(8n)\le R/(8n)$.
Combining $\log b\le H$ from \eqref{reduce} with
$\sum_{j\in I_R}\lambda_j\le R/8$ and $|J_R|\le n-1$, we obtain
\[
 \log b_R\le H+R/8\le R/4,\qquad
 \log Q\le H+R/8+(n-1)R\le nR.
\]

For $j\in I_R\cup J_R$, \eqref{reduce} gives
$h_j\le R+H+\log r\le1.1R$ and $v_p(c_j)\le v_p(f_j)$.
Hence $v_p(c_j)\log p\le M_p(R)$ for every prime $p$.
Taking the maximum over the denominators defining $Q$ gives
$v_p(Q)\log p\le v_p(b)\log p+M_p(R)$. Summing over $p>P$, we find
\[
 \log Q_{>P}\le\log b+\sum_{p>P}M_p(R)
 \le H+\frac{R}{8n}\le\frac{R}{4n}.
\]
Multiplying the difference in \eqref{tail-sum} by $Q$ gives
a sum of $1+|J_R|\le n$ integers
\[
 M=\frac{Qa_R}{b_R},\qquad -\frac{Q}{c_j}\quad(j\in J_R).
\]
Since the sum is positive, $M$ exceeds the sum of the
absolute values of all the negative terms. Thus $M$ is the
largest absolute value, and no nonempty subsum vanishes.

Since $Q/b_R$ and each $Q/c_j$ with $j\in J_R$ divide $Q$, we have
\[
 \frac{M_{>P}}{M}
 =\frac{(a_R)_{>P}(Q/b_R)_{>P}}{Qa_R/b_R}
 \le\frac{b_R Q_{>P}}{Q},\qquad
 (-Q/c_j)_{>P}\le Q_{>P}\quad(j\in J_R).
\]
Lemma~\ref{integer-sums} with $\eta=1/(4n)$ and the upper
bound in \eqref{tail-sum} now give
\[
 C M^{-1/(4n)}
 \le Qr e^{-R}\frac{M_{>P}}{M}(Q_{>P})^{|J_R|}
 \le r b_R e^{-R}(Q_{>P})^n
 \le r e^{-R/2}.
\]
As $P=560n^2$, the constant $C>0$ depends only on $n$.
The bound $a_R/b_R\le u\le r$ gives
$M\le Qr\le r e^{nR}$ and therefore
$M^{-1/(4n)}\ge r^{-1/(4n)}e^{-R/4}$.
It follows that $C e^{R/4}\le r^{1+1/(4n)}$, which is
impossible for $R\ge r^{100}$ once $r$ is sufficiently large
in terms of $n$.
\end{proof}

The first two alternatives in Lemma~\ref{powers-of-two}
can be counted by fixing a label and summing over $R$.
For the third, the required sum is precisely the one
estimated in \eqref{prime-sum}.

\begin{proof}[Proof of Theorem~\ref{main}\textnormal{(ii)}]
Fix an integer $n\ge5$ and set $P=560n^2$.
Let $N$ be the number of powers of two $R$ in
$[r^{100},\lambda_z)$. All sums over $R$ below are over
these powers of two. For $r$ sufficiently large in terms
of $n$, Lemma~\ref{powers-of-two} gives
\[
 N\le 8\sum_R\frac1R\sum_{j\in I_R}\lambda_j
      +\frac1n\sum_R|J_R|
      +8n\sum_R\frac1R\sum_{p>P}M_p(R).
\]
Indeed, each $R$ contributes at least one to the right-hand side.

Only labels with $\lambda_j>0$ contribute to the first sum.
For such a label, $j\in I_R$ if and only if $R\ge n\lambda_j$.
The sum of $\lambda_j/R$ over these powers of two is bounded by
the geometric series with first term $1/n$ and ratio $1/2$.
Since $|A|\le r$, it follows that
$\sum_R R^{-1}\sum_{j\in I_R}\lambda_j\le 2r/n$.

Similarly, $j\in J_R$ if and only if $\lambda_j\le R<n\lambda_j$.
Each label therefore belongs to at most $1+\log_2 n$ of the
sets $J_R$, so $\sum_R|J_R|\le(1+\log_2 n)r$.
Bounding the third sum by \eqref{prime-sum} and substituting
$P=560n^2$, we obtain
\[
 N\le\frac{16r}{n}+\frac{(1+\log_2 n)r}{n}
       +8n\frac{70r}{P}
   =\frac{(18+\log_2 n)r}{n}.
\]

The smallest power of two greater than or equal to $r^{100}$
is less than $2r^{100}$. After $N$ doublings it is at least
$\lambda_z$, so $\lambda_z<2^{N+1}r^{100}$.
By \eqref{reduce}, Proposition~\ref{height} and $d\le r$,
we have $\log\kappa\le dH+\log r\le90r^8$.
Since $\FPdim(\calC)=\kappa c_z$, we obtain
\[
 \log\FPdim(\calC)=\log\kappa+\lambda_z
 \le90r^8+2r^{100}\exp\!\left(\frac{(18+\log_2 n)\log2}{n}\,r\right).
\]
Given $\varepsilon>0$, choose $n\ge5$ so that
$(18+\log_2 n)\log2/n<\varepsilon/2$. With this $n$ fixed,
choose $r_0(\varepsilon)$ so that the preceding estimate and
$90r^8+2r^{100}\le\exp(\varepsilon r/2)$ both hold for all
$r\ge r_0(\varepsilon)$. Then
$\log\FPdim(\calC)\le\exp(\varepsilon r)$, proving \eqref{sublinear}.
\end{proof}
\medskip

\noindent\textbf{Declaration of AI use.}
ChatGPT was used as a research assistant.
The author retains full responsibility for the final version
of the manuscript.
\small
\bibliographystyle{plain}
\bibliography{ref}

@article{Martinet,
  author  = {Martinet, Jacques},
  title   = {Le th{\'e}or{\`e}me de {Herbrand} sur les unit{\'e}s},
  journal = {S{\'e}minaire de th{\'e}orie des nombres de Bordeaux},
  year    = {1968--1969},
  pages   = {1--11},
  note    = {Expos{\'e} no.~10},
  url     = {https://www.numdam.org/item/STNB_1968-1969____A10_0/}
}

@article {BNRW,
    AUTHOR = {Bruillard, Paul and Ng, Siu-Hung and Rowell, Eric C. and
              Wang, Zhenghan},
     TITLE = {Rank-finiteness for modular categories},
   JOURNAL = {J. Amer. Math. Soc.},
  FJOURNAL = {Journal of the American Mathematical Society},
    VOLUME = {29},
      YEAR = {2016},
    NUMBER = {3},
     PAGES = {857--881},
       DOI = {10.1090/jams/842},
       URL = {https://doi.org/10.1090/jams/842},
}

@article {DLN,
    AUTHOR = {Dong, Chongying and Lin, Xingjun and Ng, Siu-Hung},
     TITLE = {Congruence property in conformal field theory},
   JOURNAL = {Algebra Number Theory},
  FJOURNAL = {Algebra \& Number Theory},
    VOLUME = {9},
      YEAR = {2015},
    NUMBER = {9},
     PAGES = {2121--2166},
       DOI = {10.2140/ant.2015.9.2121},
       URL = {https://doi.org/10.2140/ant.2015.9.2121},
}

@article {DGNO,
    AUTHOR = {Drinfeld, Vladimir and Gelaki, Shlomo and Nikshych, Dmitri and
              Ostrik, Victor},
     TITLE = {On braided fusion categories {I}},
   JOURNAL = {Selecta Math. (N.S.)},
  FJOURNAL = {Selecta Mathematica. New Series},
    VOLUME = {16},
      YEAR = {2010},
    NUMBER = {1},
     PAGES = {1--119},
       DOI = {10.1007/s00029-010-0017-z},
       URL = {https://doi.org/10.1007/s00029-010-0017-z},
}

@article {ENO,
    AUTHOR = {Etingof, Pavel and Nikshych, Dmitri and Ostrik, Victor},
     TITLE = {On fusion categories},
   JOURNAL = {Ann. of Math. (2)},
  FJOURNAL = {Annals of Mathematics. Second Series},
    VOLUME = {162},
      YEAR = {2005},
    NUMBER = {2},
     PAGES = {581--642},
       DOI = {10.4007/annals.2005.162.581},
       URL = {https://doi.org/10.4007/annals.2005.162.581},
}

@article {Evertse,
    AUTHOR = {Evertse, Jan-Hendrik},
     TITLE = {On sums of {$S$}-units and linear recurrences},
   JOURNAL = {Compositio Math.},
  FJOURNAL = {Compositio Mathematica},
    VOLUME = {53},
      YEAR = {1984},
    NUMBER = {2},
     PAGES = {225--244},
       URL = {https://www.numdam.org/item/CM_1984__53_2_225_0/},
}

@book {EGNO,
    AUTHOR = {Etingof, Pavel and Gelaki, Shlomo and Nikshych, Dmitri and
              Ostrik, Victor},
     TITLE = {Tensor categories},
    SERIES = {Mathematical Surveys and Monographs},
    VOLUME = {205},
 PUBLISHER = {American Mathematical Society, Providence, RI},
      YEAR = {2015},
       URL = {https://math.mit.edu/~etingof/egnobookfinal.pdf},
}

@book {Neukirch,
    AUTHOR = {Neukirch, J{\"u}rgen},
     TITLE = {Algebraic number theory},
    SERIES = {Grundlehren der mathematischen Wissenschaften},
    VOLUME = {322},
      NOTE = {Translated from the German by Norbert Schappacher},
 PUBLISHER = {Springer-Verlag},
   ADDRESS = {Berlin},
      YEAR = {1999},
       DOI = {10.1007/978-3-662-03983-0},
       URL = {https://doi.org/10.1007/978-3-662-03983-0},
}

@incollection {NS1,
    AUTHOR = {Ng, Siu-Hung and Schauenburg, Peter},
     TITLE = {Higher {F}robenius--{S}chur indicators for pivotal categories},
 BOOKTITLE = {Hopf algebras and generalizations},
    SERIES = {Contemp. Math.},
    VOLUME = {441},
     PAGES = {63--90},
 PUBLISHER = {Amer. Math. Soc.},
   ADDRESS = {Providence, RI},
      YEAR = {2007},
       DOI = {10.1090/conm/441/08500},
       URL = {https://doi.org/10.1090/conm/441/08500},
}

@article {NS2,
    AUTHOR = {Ng, Siu-Hung and Schauenburg, Peter},
     TITLE = {Frobenius--{S}chur indicators and exponents of spherical
              categories},
   JOURNAL = {Adv. Math.},
  FJOURNAL = {Advances in Mathematics},
    VOLUME = {211},
      YEAR = {2007},
    NUMBER = {1},
     PAGES = {34--71},
       DOI = {10.1016/j.aim.2006.07.017},
       URL = {https://doi.org/10.1016/j.aim.2006.07.017},
}

@article {Ostrik,
    AUTHOR = {Ostrik, Victor},
     TITLE = {On formal codegrees of fusion categories},
   JOURNAL = {Math. Res. Lett.},
  FJOURNAL = {Mathematical Research Letters},
    VOLUME = {16},
      YEAR = {2009},
    NUMBER = {5},
     PAGES = {895--901},
       DOI = {10.4310/MRL.2009.v16.n5.a11},
       URL = {https://doi.org/10.4310/MRL.2009.v16.n5.a11},
}

@book {Washington,
    AUTHOR = {Washington, Lawrence C.},
     TITLE = {Introduction to cyclotomic fields},
    SERIES = {Graduate Texts in Mathematics},
    VOLUME = {83},
 PUBLISHER = {Springer-Verlag},
   ADDRESS = {New York},
      YEAR = {1982},
      ISBN = {0-387-90622-3},
       DOI = {10.1007/978-1-4684-0133-2},
       URL = {https://doi.org/10.1007/978-1-4684-0133-2},
}

@misc{BP,
  author = {Burciu, Sebastian and Palcoux, S{\'e}bastien},
  title = {Burnside type results for fusion categories},
  howpublished = {Preprint, arXiv:2302.07604v11},
  year = {2025}
}

@misc{CPS,
  author = {Czenky, Agustina and Plavnik, Julia and Schopieray, Andrew},
  title = {On {Frobenius--Schur} exponent bounds},
  howpublished = {Preprint, arXiv:2404.06643v2},
  year = {2026}
}

@article{Oriat,
  author = {Oriat, Bernard},
  title = {Sur l'article de {H. W. Leopoldt} intitul{\'e}
    {{\textquotedblleft {\"U}ber Einheitengruppe und Klassenzahl reeller abelscher Zahlk{\"o}rper\textquotedblright}}},
  journal = {Publ. Math. Fac. Sci. Besan{\c{c}}on Th{\'e}orie des Nombres},
  year = {1975},
  pages = {1--35},
  note = {Art. 5, doi:10.5802/pmb.a-5}
}
\end{document}